\documentclass[11pt,reqno]{amsart}
\usepackage{amsmath,amssymb,amsthm,amscd,latexsym}
\usepackage{graphicx}
\usepackage[all,cmtip]{xy}
\usepackage{wrapfig}
\usepackage{color}
\usepackage{enumerate}
\usepackage{cases}
\usepackage[top=30mm,bottom=30mm,left=30mm,right=30mm]{geometry}
\usepackage{graphics}
\usepackage{tikz}
\tikzset{dot/.style={circle,fill=black,inner sep=0pt,minimum size=5pt}}
\tikzset{vertex/.style={circle,draw,font=\footnotesize,inner sep=0.5pt}}
\usepackage{cellspace}
\usetikzlibrary{arrows.meta}
\tikzset{>={Latex}}
\usepackage{pxpgfmark}
\usepackage{multirow}
\usepackage{comment}
\usepackage[colorlinks=true,linkcolor=blue,citecolor=red]{hyperref}
\usepackage{bookmark}

\usetikzlibrary{patterns}
\usetikzlibrary{intersections, calc,decorations.markings}

\numberwithin{equation}{section}
\theoremstyle{definition}
\newtheorem{example}{Example}[section]
\newtheorem{definition}[example]{Definition}

\theoremstyle{plain}
\newtheorem{lemma}[example]{Lemma}
\newtheorem{theorem}[example]{Theorem}
\newtheorem{proposition}[example]{Proposition}
\newtheorem{corollary}[example]{Corollary}

\DeclareMathOperator{\diag}{{\rm diag}}

\DeclareMathOperator{\Hom}{{\rm Hom}}
\DeclareMathOperator{\proj}{{\rm proj}}

\DeclareMathOperator{\id}{{\rm id}}

\title[Dense $g$-fans]
{Cluster algebras and Jacobian algebras\\
	with dense $g$-fans}
\author{Toshiya Yurikusa}
\address{Department of Mathematics, Osaka Metropolitan University, Osaka 558-8585, Japan}
\email{yurikusa@omu.ac.jp}

\begin{document}
\begin{abstract}
	We prove density of the $g$-fans for the exceptional types $G_2^{(\ast,+)}$, $G_2^{(\ast,\ast)}$, $F_4^{(\ast,+)}$, $F_4^{(\ast,\ast)}$ and $X_6$. Together with known results, this completes the classification of cluster algebras with dense $g$-fans associated with skew-symmetrizable integer matrices. For each quiver of type $X_7$, we describe the closure of the support of its $g$-fan explicitly as a closed half-space. As a consequence, we also complete the classification of finite-dimensional Jacobian algebras with non-degenerate potentials whose $g$-fans are dense.
\end{abstract}
\maketitle
\tableofcontents

\section{Introduction}
	Cluster algebras, introduced by Fomin and Zelevinsky \cite{FZ02}, are commutative algebras with generators called cluster variables. These variables are grouped into sets called clusters, which are related by mutations. The $g$-vectors introduced in \cite{FZ07} give a geometric way to study this combinatorial structure. For an $n\times n$ skew-symmetrizable integer matrix $B$, the $g$-vectors in each cluster of the cluster algebra associated with $B$ span a simplicial cone in $\mathbb{R}^n$. These cones and their faces form a simplicial fan \cite{GHKK18}, called the \emph{$g$-vector fan}, or simply the \emph{$g$-fan}, of $B$ and denoted by $\mathcal{F}(B)$.
	
	The $g$-fan can be realized in the tropicalization of the dual cluster $\mathcal{X}$-variety \cite{FG09,GHKK18}, where its maximal cones correspond to the cluster chambers of the associated scattering diagram. It also determines the toric special fiber of a flat degeneration of the specially completed cluster $\mathcal{X}$-variety \cite{BFMN20}. In finite type, the $g$-fan is the normal fan of a generalized associahedron \cite{HPS18} (see \cite{CFZ02} for the classical polytopal realization).
	
	We write $F(B)$ for the support of $\mathcal{F}(B)$, that is, the union of its cones. The fan is \emph{complete}, meaning that $F(B)=\mathbb{R}^n$, if and only if $B$ is of finite type \cite{Re14,N24,Y25}. Thus $F(B)$ is a proper subset of $\mathbb{R}^n$ in infinite type, but in affine type its closure is all of $\mathbb{R}^n$ as follows from the description of the $g$-fan in \cite{RS18}. This leads us to ask for which matrices $B$ the $g$-fan is \emph{dense}, meaning that $\overline{F(B)}=\mathbb{R}^n$. Whenever the $g$-fan is dense, its support is not contained in any closed half-space through the origin, and hence the full Fock-Goncharov conjecture holds for the associated cluster variety with principal coefficients \cite[Proposition~0.14]{GHKK18}.
	
	If $\mathcal{F}(B)$ is dense, then $B$ is \emph{mutation-finite}, that is, its mutation class is finite \cite[Theorem~2.27]{Y23}. Since density can be checked componentwise, the classification of mutation-finite matrices due to \cite{FeST12u,FeST12s} reduces the problem to connected $2\times2$ matrices, matrices of finite or affine type, matrices from weighted orbifolds, and the nine exceptional types in Figure~\ref{fig:exceptional diagrams}. In the acyclic case, which includes rank two, the $g$-fan is dense if and only if each connected component of $B$ is of finite or affine type \cite[Theorem~1.1]{Y23}. The density problem for surfaces and weighted orbifolds was settled in \cite{Y20,Y26}, and for several exceptional types was settled in \cite{PY23} using Jacobian algebras.
	
	In this paper, we prove that the $g$-fans are dense for the five exceptional types
	\[
	G_2^{(\ast,+)},\quad
	G_2^{(\ast,\ast)},\quad F_4^{(\ast,+)},\quad F_4^{(\ast,\ast)},\quad X_6.
	\]
	The density result for type $X_6$ also appears in \cite[Theorem~6.1]{S26}. We deduce it from our description of the closure of the support in type $X_7$. Combining our results with the known cases gives the following classification.
	
	\begin{theorem}\label{thm:cluster-classification}
		Let $B=(b_{ij})$ be a connected skew-symmetrizable integer matrix. Then $\mathcal{F}(B)$ is dense if and only if $B$ is mutation-finite and does not belong to any of the following classes:
		\begin{enumerate}
			\item $2\times2$ matrices with $|b_{12}b_{21}|>4$;
			\item exchange matrices of tagged triangulations of weighted orbifolds with empty boundary and exactly one puncture;
			\item matrices of type $X_7$.
		\end{enumerate}
	\end{theorem}
	
	Combining Theorem~\ref{thm:cluster-classification} with \cite[Proposition~0.14]{GHKK18} and \cite[Lemma~5.20]{MQ23}, we obtain the following consequence for theta bases. For each matrix $B$ with a dense $g$-fan in Theorem~\ref{thm:cluster-classification}, the theta basis of the upper cluster algebra with principal coefficients and invertible frozen variables is atomic (Corollary~\ref{cor:gfan-atomicity}). Thus an element is a nonnegative integer combination of theta functions if and only if its Laurent expansion in every cluster has nonnegative integer coefficients.
	
	Non-density in type $X_7$ follows from \cite[Proposition~2]{S14}. We show that the closure of the support is a half-space, as for once-punctured closed surfaces \cite[Theorem~1.2]{Y20}. For the representative $B$ of Section~\ref{sec:x7}, Proposition~\ref{x7:thm:halfspace} gives
	\[
	\overline{F(B)}=\left\{\mathbf{x}\in\mathbb{R}^7\;\middle|\;
	2x_1+\sum_{i=2}^7x_i\ge0\right\}.
	\]
	For the other representative $B'=\mu_1(B)$, the same proposition gives $\overline{F(B')}=\{\mathbf{y}\in\mathbb{R}^7\mid \sum_{i=1}^7 y_i\ge0\}$. These formulas settle the $X_7$ part of \cite[Conjecture~5.18]{PY23} since $-B$ is obtained from $B$ by a permutation fixing vertex~$1$ and hence $\overline{F(-B)}=\overline{F(B)}$. The $X_6$ part follows from the density result above.
	
	The same question also arises in the representation theory of finite-dimensional algebras. For a finite-dimensional algebra $A$ over a field, each basic two-term silting complex over $A$ gives a cone spanned by the $g$-vectors of its indecomposable direct summands. These cones and their faces form a simplicial fan \cite{AIR14,DIJ19} (see also \cite{DF15,AHIKM22}). We denote this fan by $\mathcal{F}(A)$ and its support by $F(A)$. Two-term silting complexes correspond to support $\tau$-tilting modules \cite{AIR14}, and the fan is complete if and only if $A$ is $\tau$-tilting finite \cite[Theorem~4.7]{A21}. The algebra $A$ is called \emph{$g$-tame} if its $g$-fan is dense \cite{AY23}. Working over an algebraically closed field, Plamondon and the author \cite{PY23} proved that finite-dimensional tame algebras are $g$-tame and used this result, together with the results for surfaces, to classify $g$-tame finite-dimensional Jacobian algebras with non-degenerate potentials, except for types $X_6$ and $X_7$. The Jacobian algebras of these two types are wild \cite[Theorem~1.2(iii)]{GLS16}, and hence the result for tame algebras does not apply to them. Our results settle these two cases and give the following theorem.
	
	\begin{theorem}\label{thm:jacobian-classification}
		Let $K$ be a field, $Q$ a finite connected quiver without loops or $2$-cycles, and $W$ a non-degenerate potential on $Q$ over $K$ such that $J(Q,W)$ is finite dimensional. Then $J(Q,W)$ is $g$-tame if and only if $Q$ is mutation-finite and is not a quiver with two vertices and at least three parallel arrows.
	\end{theorem}
	
	For type $X_7$, the cluster $g$-fan is not dense, while the Jacobian algebra is $g$-tame. The relation between the two fans is explained by the inclusion
	\[
	F(B)\cup\bigl(-F(-B)\bigr)\subseteq F(J(Q,W)),
	\]
	where $B$ is the exchange matrix of $Q$ (see Proposition~\ref{prop:cluster-jacobian}). The two sets on the left are the unions of the $g$-vector cones in the connected components of the two-term silting mutation graph containing $J(Q,W)$ and $J(Q,W)[1]$, respectively (see Subsection~\ref{sec:mutation graph}). For the representative $B$ of Section~\ref{sec:x7}, their closures are opposite closed half-spaces. Thus the two components are distinct, and the density of the union of their cones rules out any other components. Corollary~\ref{cor:gfan-silting-components} determines the connected components for every mutation-finite $Q$ under the hypotheses of Theorem~\ref{thm:jacobian-classification}. In particular, it confirms the additive reachability conjecture (see e.g. \cite[Conjecture~2.9]{BFL26}) for the associated cluster categories.
	
	For a disconnected matrix or quiver, the corresponding fan is the product of the fans of its connected components. Thus the disconnected cases follow by applying the theorems to each connected component.
	
	The main step in our proofs is a height reduction criterion (Theorem~\ref{thm:criterion}). We consider a closed set $S\subseteq\mathbb{R}^n$ that is stable under nonnegative scaling and invariant under a group of mutation loops. To prove that $S=\mathbb{R}^n$, it suffices by closedness and scaling to show that $S$ contains every lattice point. To this end, we choose an explicit subset $T\subseteq S$ and a height function that takes positive integer values on lattice points outside $T$. For each such point, we find a mutation loop that either sends it into $T$ or decreases its height. Since these mutation loops preserve the lattice, repeated reduction eventually takes the point into $T$, and the invariance of $S$ implies that the original point also lies in $S$.
	
	For $B$ of type $G_2^{(\ast,+)}$, $G_2^{(\ast,\ast)}$, $F_4^{(\ast,+)}$ or $F_4^{(\ast,\ast)}$, we take $S=\overline{F(B)}$. For type $X_7$, we take the union of $\overline{F(B)}$ and the opposite closed half-space. Deleting vertex $7$ gives a quiver of type $X_6$. Since the half-space $\overline{F(B)}$ projects onto $\mathbb{R}^6$, the projection property for cluster cones (Proposition~\ref{prop:projection}) yields density in type $X_6$ (Corollary~\ref{x:prop:density}). Several steps reduce to finite checks of linear inequalities, which are treated in Appendix~\ref{app:verification} with a supplementary program that verifies certificates for the computations.

\addtocontents{toc}{\protect\setcounter{tocdepth}{2}}
\section{Preliminaries}\label{sec:prelim}
	In this section, we recall the definitions and basic properties of $g$-fans. We write $[a]_+=\max\{a,0\}$ and $[a]_-=\min\{a,0\}$. Inequalities between vectors or matrices are understood entrywise. All closures are taken in the usual topology.
	
	\subsection{Matrix mutations and diagrams}
		Let $n$ be a positive integer. An $n\times n$ integer matrix $B=(b_{ij})$ is said to be \emph{skew-symmetrizable} if there is a positive integer diagonal matrix $D=\diag(d_1,\ldots,d_n)$ such that $DB$ is skew-symmetric, that is, $d_ib_{ij}=-d_jb_{ji}$. We call $D$ a \emph{symmetrizer} of $B$. We recall matrix mutation in its rectangular form so that the same rule can be used to mutate the exchange matrix and the $C$-matrix together in Definition~\ref{def:g-seeds}.
		
		\begin{definition}\label{def:matrix mutation}
			Let $m\ge n$ be positive integers and $B=(b_{ij})$ an $m\times n$ integer matrix whose upper part $(b_{ij})_{1\le i,j\le n}$ is skew-symmetrizable. The \emph{mutation} of $B$ at $k\in\{1,\ldots,n\}$ is the matrix $\mu_k(B)=(b'_{ij})$ defined by
			\[
			b'_{ij}=\begin{cases}
				-b_{ij}&\text{if $i=k$ or $j=k$},\\
				b_{ij}+b_{ik}[b_{kj}]_++[-b_{ik}]_+b_{kj}&\text{otherwise}.
			\end{cases}
			\]
		\end{definition}
		
		It is easy to check that the upper part of $\mu_k(B)$ is skew-symmetrizable with the same symmetrizer as the upper part of $B$. Moreover, $\mu_k$ is an involution, that is, $\mu_k\mu_k(B)=B$. For a word $w=(k_1,\ldots,k_\ell)$ in $\{1,\ldots,n\}$, we write $B_w=\mu_{k_\ell}\cdots\mu_{k_1}(B)$ with $B_{\varnothing}=B$.
		
		Two $n\times n$ skew-symmetrizable matrices are said to be \emph{mutation-equivalent} if one is obtained from the other by a finite sequence of mutations, up to relabeling. The \emph{mutation class} of $B$ is the set of matrices mutation-equivalent to $B$. If the mutation class is finite, then $B$ is called \emph{mutation-finite}.
		
\begin{figure}[htp]
			\begin{tabular}{Sc|Sc||Sc|Sc}
				\multicolumn{2}{c||}{Dynkin graphs}&\multicolumn{2}{c}{extended Dynkin graphs}
				\\\hline\hline
				\multirow{3}{*}{$A_n$}&
				\multirow{3}{*}{\begin{tikzpicture}[baseline=-3pt,scale=0.7]
					\draw(0,0)--(2,0);\draw(3,0)--(4,0);\draw[dotted](2,0)--(3,0);
					\node[dot]at(0,0){};\node[dot]at(1,0){};\node[dot]at(4,0){};
				\end{tikzpicture}}
				&$A_1^{(1)}$&
				\begin{tikzpicture}[baseline=0pt]
					\draw(0,0)--node[above]{$4$}(1,0);
					\node[dot]at(0,0){};\node[dot]at(1,0){};
				\end{tikzpicture}
				\\\cline{3-4}
				&&$A_n^{(1)}$&
				\begin{tikzpicture}[baseline=5pt,scale=0.7]
					\draw(0,0)--(2,0);\draw(3,0)--(4,0);\draw[dotted](2,0)--(3,0);
					\draw(0,0)--(2,1)--(4,0);
					\node[dot]at(0,0){};\node[dot]at(1,0){};\node[dot]at(4,0){};
					\node[dot]at(2,1){};
				\end{tikzpicture}
				\\\hline
				\multirow{3}{*}{$\begin{matrix}B_n\\\rotatebox{90}{=}\\C_n\end{matrix}$} &
				\multirow{3}{*}{\begin{tikzpicture}[baseline=-3pt,scale=0.7]
					\draw(0,0)--node[above]{$2$}(1,0)--(2,0);
					\draw(3,0)--(4,0);\draw[dotted](2,0)--(3,0);
					\node[dot]at(0,0){};\node[dot]at(1,0){};\node[dot]at(4,0){};
				\end{tikzpicture}}
				&$B_n^{(1)}$&
				\begin{tikzpicture}[baseline=-3pt,scale=0.7]
					\draw(0,0)--node[above]{$2$}(1,0)--(2,0);
					\draw(3,0)--(4,0);\draw[dotted](2,0)--(3,0);
					\draw(4.7,0.7)--(4,0)--(4.7,-0.7);
					\node[dot]at(0,0){};\node[dot]at(1,0){};\node[dot]at(4,0){};
					\node[dot]at(4.7,0.7){};\node[dot]at(4.7,-0.7){};
				\end{tikzpicture}
				\\\cline{3-4}
				&&$C_n^{(1)}$&
				\begin{tikzpicture}[baseline=0pt,scale=0.7]
					\draw(0,0)--node[above]{$2$}(1,0)--(2,0);
					\draw(3,0)--(4,0)--node[above]{$2$}(5,0);
					\draw[dotted](2,0)--(3,0);
					\node[dot]at(0,0){};\node[dot]at(1,0){};
					\node[dot]at(4,0){};\node[dot]at(5,0){};
				\end{tikzpicture}
				\\\hline
				$D_n$&
				\begin{tikzpicture}[baseline=-3pt,scale=0.7]
					\draw(0,0)--(2,0);
					\draw(3,0)--(4,0);\draw[dotted](2,0)--(3,0);
					\draw(4.7,0.7)--(4,0)--(4.7,-0.7);
					\node[dot]at(0,0){};\node[dot]at(1,0){};\node[dot]at(4,0){};
					\node[dot]at(4.7,0.7){};\node[dot]at(4.7,-0.7){};
				\end{tikzpicture}
				&$D_n^{(1)}$&
				\begin{tikzpicture}[baseline=-3pt,scale=0.7]
					\draw(0,0)--(2,0);
					\draw(3,0)--(4,0);\draw[dotted](2,0)--(3,0);
					\draw(4.7,0.7)--(4,0)--(4.7,-0.7);
					\node[dot]at(0,0){};\node[dot]at(1,0){};\node[dot]at(4,0){};
					\node[dot]at(4.7,0.7){};\node[dot]at(4.7,-0.7){};
					\draw(-0.7,0.7)--(0,0)--(-0.7,-0.7);
					\node[dot]at(-0.7,0.7){};\node[dot]at(-0.7,-0.7){};
				\end{tikzpicture}
				\\\hline
				$E_6$&
				\begin{tikzpicture}[baseline=5pt,scale=0.7]
					\draw(-2,0)--(2,0);\draw(0,0)--(0,1);
					\node[dot]at(0,0){};\node[dot]at(1,0){};\node[dot]at(2,0){};
					\node[dot]at(-2,0){};\node[dot]at(-1,0){};\node[dot]at(0,1){};
				\end{tikzpicture}
				&$E_6^{(1)}$&
				\begin{tikzpicture}[baseline=15pt,scale=0.7]
					\draw(-2,0)--(2,0);\draw(0,0)--(0,2);
					\node[dot]at(0,0){};\node[dot]at(1,0){};\node[dot]at(2,0){};
					\node[dot]at(-2,0){};\node[dot]at(-1,0){};
					\node[dot]at(0,1){};\node[dot]at(0,2){};
				\end{tikzpicture}
				\\\hline
				$E_7$&
				\begin{tikzpicture}[baseline=5pt,scale=0.7]
					\draw(-2,0)--(3,0);\draw(0,0)--(0,1);
					\node[dot]at(0,0){};\node[dot]at(0,1){};
					\node[dot]at(1,0){};\node[dot]at(2,0){};\node[dot]at(3,0){};
					\node[dot]at(-2,0){};\node[dot]at(-1,0){};
				\end{tikzpicture}
				&$E_7^{(1)}$&
				\begin{tikzpicture}[baseline=5pt,scale=0.7]
					\draw(-3,0)--(3,0);\draw(0,0)--(0,1);
					\node[dot]at(0,0){};\node[dot]at(0,1){};
					\node[dot]at(1,0){};\node[dot]at(2,0){};\node[dot]at(3,0){};
					\node[dot]at(-1,0){};\node[dot]at(-2,0){};\node[dot]at(-3,0){};
				\end{tikzpicture}
				\\\hline
				$E_8$&
				\begin{tikzpicture}[baseline=15pt,scale=0.7]
					\draw(-1,0)--(4,0);\draw(0,0)--(0,2);
					\node[dot]at(0,0){};\node[dot]at(0,1){};\node[dot]at(0,2){};
					\node[dot]at(1,0){};\node[dot]at(2,0){};\node[dot]at(3,0){};
					\node[dot]at(4,0){};\node[dot]at(-1,0){};
				\end{tikzpicture}
				&$E_8^{(1)}$&
				\begin{tikzpicture}[baseline=15pt,scale=0.7]
					\draw(-1,0)--(5,0);\draw(0,0)--(0,2);
					\node[dot]at(0,0){};\node[dot]at(0,1){};\node[dot]at(0,2){};
					\node[dot]at(1,0){};\node[dot]at(2,0){};\node[dot]at(3,0){};
					\node[dot]at(4,0){};\node[dot]at(5,0){};\node[dot]at(-1,0){};
				\end{tikzpicture}
				\\\hline
				$F_4$&
				\begin{tikzpicture}[baseline=0pt]
					\draw(0,0)--node[above]{$2$}(3,0);
					\node[dot]at(0,0){};\node[dot]at(1,0){};
					\node[dot]at(2,0){};\node[dot]at(3,0){};
				\end{tikzpicture}
				&$F_4^{(1)}$&
				\begin{tikzpicture}[baseline=0pt]
					\draw(0,0)--node[above]{$2$}(3,0)--(4,0);
					\node[dot]at(0,0){};\node[dot]at(1,0){};
					\node[dot]at(2,0){};\node[dot]at(3,0){};\node[dot]at(4,0){};
				\end{tikzpicture}
				\\\hline
				$G_2$&
				\begin{tikzpicture}[baseline=0pt]
					\draw(0,0)--node[above]{$3$}(1,0);
					\node[dot]at(0,0){};\node[dot]at(1,0){};
				\end{tikzpicture}
				&$G_2^{(1)}$&
				\begin{tikzpicture}[baseline=0pt]
					\draw(0,0)--node[above]{$3$}(1,0)--(2,0);
					\node[dot]at(0,0){};\node[dot]at(1,0){};\node[dot]at(2,0){};
				\end{tikzpicture}
			\end{tabular}
			\caption{Dynkin graphs and extended Dynkin graphs, where unspecified weights are one.}
			\label{fig:Dynkin}
		\end{figure}
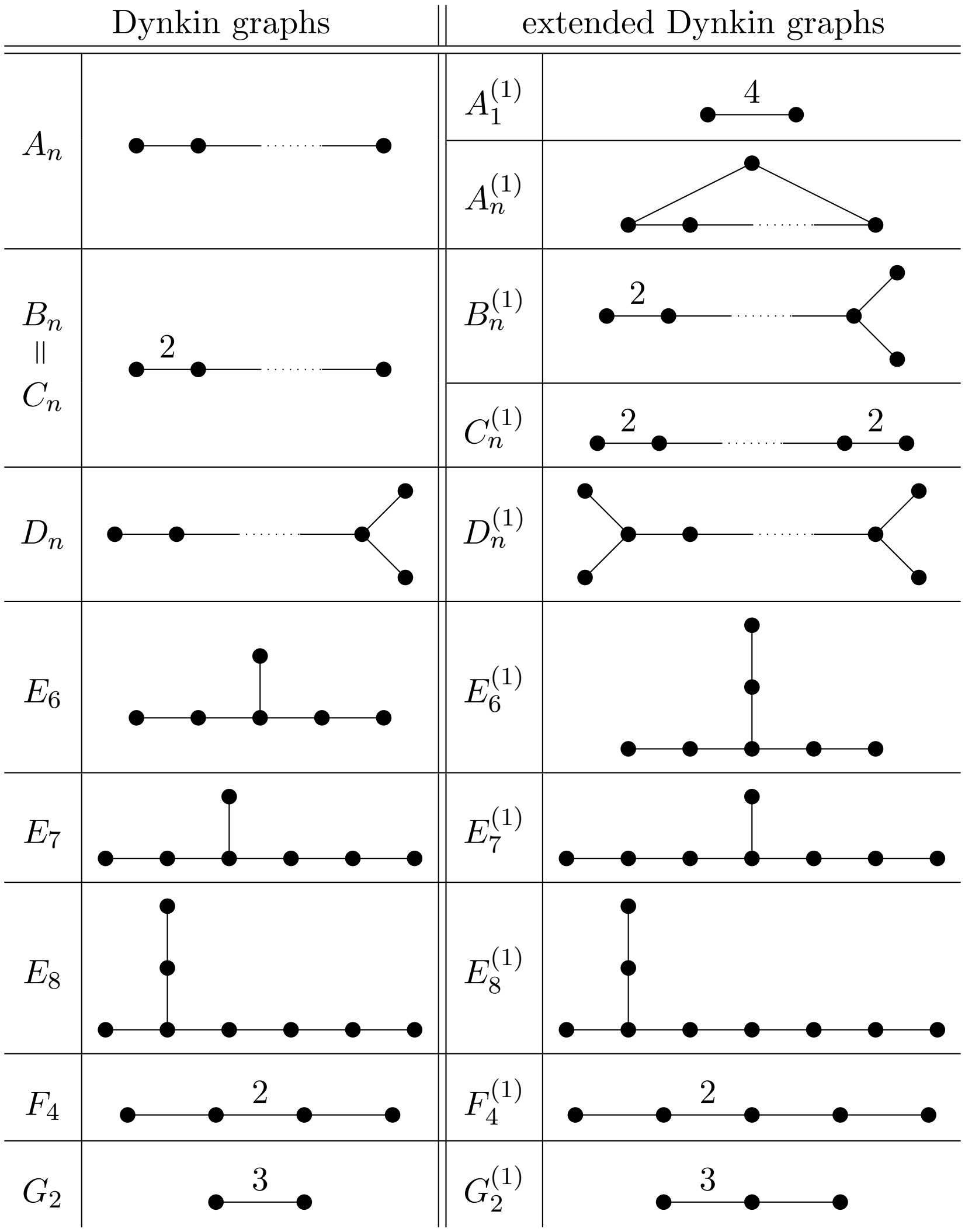

		The \emph{diagram} of $B$ is a weighted directed graph $\mathcal{D}(B)$ with vertices $1,\ldots,n$ such that there is an arrow $j\to i$ of weight $|b_{ij}b_{ji}|$ if and only if $b_{ij}>0$. When $B$ is skew-symmetric, $\mathcal{D}(B)$ is identified with a quiver with $[b_{ij}]_+$ arrows $j\to i$. We say that $B$ is
		\begin{itemize}
			\item \emph{connected} if $\mathcal{D}(B)$ is connected;
			\item \emph{acyclic} if $\mathcal{D}(B)$ has no oriented cycles;
			\item of \emph{type $\mathcal{D}$} if it is mutation-equivalent to a matrix whose diagram is $\mathcal{D}$;
			\item of \emph{finite type} if each of its connected components is of type $\mathcal{D}$ for some Dynkin diagram $\mathcal{D}$;
			\item of \emph{affine type} if it is of type $\mathcal{D}$ for some extended Dynkin diagram $\mathcal{D}$,
		\end{itemize}
		where \emph{Dynkin} (resp., \emph{extended Dynkin}) \emph{diagrams} are Dynkin (resp., extended Dynkin) graphs as in Figure \ref{fig:Dynkin} with arbitrary orientations except for orientations of $A_n^{(1)}$ forming an oriented cycle.
		
		For weighted orbifolds and exceptional types, we use the terminology in \cite{FeST12o,FeST12u,FeST12s}. We regard marked surfaces \cite{FoST08} as weighted orbifolds without orbifold points. The following classification is due to Felikson, Shapiro and Tumarkin.
		
\begin{figure}[htp]
			\begin{tabular}{Sc|Sc||Sc|Sc}
				$E_6^{(1,1)}$&
				\begin{tikzpicture}[baseline=-3pt,scale=0.8]
					\node[dot](l1)at(-1,0){};\node[dot](l)at(0,0){};\node[dot](r)at(1,0){};
					\node[dot](r1)at(2,0){};\node[dot](r2)at(3,0){};\node[dot](r3)at(4,0){};
					\node[dot](u)at(0.5,1){};\node[dot](d)at(0.5,-1){};
					\draw[<-](l1)--(l);\draw[->](u)--(l);\draw[->](l)--(d);
					\draw[->](d.120)--(u.-120);\draw[->](d.60)--(u.-60);
					\draw[->](u)--(r);\draw[->](r)--(d);\draw[<-](r)--(r1);
					\draw[->](u)--(r2);\draw[->](r2)--(d);\draw[<-](r2)--(r3);
				\end{tikzpicture}
				&$X_6$&
				\begin{tikzpicture}[baseline=-3pt,scale=0.8]
					\node[vertex](0)at(0,0){$1$};\node[vertex](d)at(0,-1){$6$};
					\node[vertex](l)at(-1,0){$3$};\node[vertex](lu)at(120:1){$2$};
					\node[vertex](r)at(1,0){$4$};\node[vertex](ru)at(60:1){$5$};
					\draw[->](d)--(0);\draw[->](0)--(l);\draw[->](lu)--(0);
					\draw[->](0)--(ru);\draw[->](r)--(0);
					\draw[->](l.30)--(lu.-90);\draw[->](l.90)--(lu.-150);
					\draw[->](ru.-30)--(r.90);\draw[->](ru.-90)--(r.150);
				\end{tikzpicture}
				\\\hline
				$E_7^{(1,1)}$ &
				\begin{tikzpicture}[baseline=-3pt,scale=0.8]
					\node[dot](l1)at(-1,0){};\node[dot](l2)at(-2,0){};
					\node[dot](l)at(0,0){};\node[dot](r)at(1,0){};
					\node[dot](r1)at(2,0){};\node[dot](r2)at(3,0){};\node[dot](r3)at(4,0){};
					\node[dot](u)at(0.5,1){};\node[dot](d)at(0.5,-1){};
					\draw[<-](l2)--(l1);\draw[<-](l1)--(l);\draw[->](u)--(l);\draw[->](l)--(d);
					\draw[->](d.120)--(u.-120);\draw[->](d.60)--(u.-60);
					\draw[->](u)--(r);\draw[->](r)--(d);
					\draw[->](u)--(r1);\draw[->](r1)--(d);
					\draw[<-](r1)--(r2);\draw[<-](r2)--(r3);
				\end{tikzpicture}
				&$X_7$&
				\begin{tikzpicture}[baseline=-3pt,scale=0.8]
					\node[vertex](0)at(0,0){$1$};
					\node[vertex](l)at(-1,0){$3$};\node[vertex](lu)at(120:1){$2$};
					\node[vertex](r)at(1,0){$4$};\node[vertex](ru)at(60:1){$5$};
					\node[vertex](ld)at(-120:1){$6$};\node[vertex](rd)at(-60:1){$7$};
					\draw[->](0)--(l);\draw[->](lu)--(0);
					\draw[->](0)--(ru);\draw[->](r)--(0);
					\draw[->](0)--(rd);\draw[->](ld)--(0);
					\draw[->](l.30)--(lu.-90);\draw[->](l.90)--(lu.-150);
					\draw[->](ru.-30)--(r.90);\draw[->](ru.-90)--(r.150);
					\draw[->](rd.150)--(ld.30);\draw[->](rd.-150)--(ld.-30);
				\end{tikzpicture}
				\\\hline
				$E_8^{(1,1)}$&
				\begin{tikzpicture}[baseline=-3pt,scale=0.8]
					\node[dot](l1)at(-1,0){};
					\node[dot](l)at(0,0){};\node[dot](r)at(1,0){};
					\node[dot](r1)at(2,0){};\node[dot](r2)at(3,0){};
					\node[dot](r3)at(4,0){};
					\node[dot](r4)at(5,0){};\node[dot](r5)at(6,0){};
					\node[dot](u)at(0.5,1){};\node[dot](d)at(0.5,-1){};
					\draw[<-](l1)--(l);\draw[->](u)--(l);\draw[->](l)--(d);
					\draw[->](d.120)--(u.-120);\draw[->](d.60)--(u.-60);
					\draw[->](u)--(r);\draw[->](r)--(d);
					\draw[->](u)--(r1);\draw[->](r1)--(d);
					\draw[<-](r1)--(r2);\draw[<-](r2)--(r3);
					\draw[<-](r3)--(r4);\draw[<-](r4)--(r5);
				\end{tikzpicture}
				\\\hline
				$F_4^{(\ast,+)}$&
				\begin{tikzpicture}[baseline=-3pt,scale=0.8]
					\node[vertex](l1)at(-1,0){$2$};\node[vertex](l2)at(-2,0){$1$};
					\node[vertex](l)at(0,0){$3$};\node[vertex](r)at(2,0){$4$};
					\node[vertex](u)at(1,1){$5$};\node[vertex](d)at(1,-1){$6$};
					\draw[<-](l2)--(l1);\draw[<-](l1)--(l);
					\draw[->](u)--node[above left]{$2$}(l);
					\draw[->](l)--node[below left]{$2$}(d);
					\draw[->](d)--node[right]{$4$}(u);
					\draw[->](u)--(r);\draw[->](r)--(d);
				\end{tikzpicture}
				&$G_2^{(\ast,+)}$&
				\begin{tikzpicture}[baseline=-3pt,scale=0.8]
					\node[vertex](l1)at(-1,0){$1$};\node[vertex](l)at(0,0){$2$};
					\node[vertex](u)at(1,1){$3$};\node[vertex](d)at(1,-1){$4$};
					\draw[<-](l1)--(l);
					\draw[->](u)--node[above left]{$3$}(l);
					\draw[->](l)--node[below left]{$3$}(d);
					\draw[->](d)--node[right]{$4$}(u);
				\end{tikzpicture}
				\\\hline
				$F_4^{(\ast,\ast)}$&
				\begin{tikzpicture}[baseline=-3pt,scale=0.8]
					\node[vertex](l1)at(-1,0){$1$};\node[vertex](r1)at(3,0){$4$};
					\node[vertex](l)at(0,0){$2$};\node[vertex](r)at(2,0){$3$};
					\node[vertex](u)at(1,1){$5$};\node[vertex](d)at(1,-1){$6$};
					\draw[->](r)--(r1);\draw[<-](l1)--(l);
					\draw[->](u)--node[above left]{$2$}(l);
					\draw[->](l)--node[below left]{$2$}(d);
					\draw[->](d)--node[right]{$4$}(u);
					\draw[->](u)--(r);\draw[->](r)--(d);
				\end{tikzpicture}
				&$G_2^{(\ast,\ast)}$&
				\begin{tikzpicture}[baseline=-3pt,scale=0.8]
					\node[vertex](l)at(0,0){$1$};\node[vertex](r)at(2,0){$2$};
					\node[vertex](u)at(1,1){$3$};\node[vertex](d)at(1,-1){$4$};
					\draw[->](u)--node[above left]{$3$}(l);
					\draw[->](l)--node[below left]{$3$}(d);
					\draw[->](d)--node[right]{$4$}(u);
					\draw[->](u)--(r);\draw[->](r)--(d);
				\end{tikzpicture}
			\end{tabular}
			\caption{Exceptional quivers and diagrams, where unspecified weights are one. The vertex labels are used in Sections~\ref{sec:gplus}--\ref{sec:x7}. Deleting vertex $7$ from the displayed quiver of type $X_7$ gives the displayed quiver of type $X_6$.}
			\label{fig:exceptional diagrams}
		\end{figure}
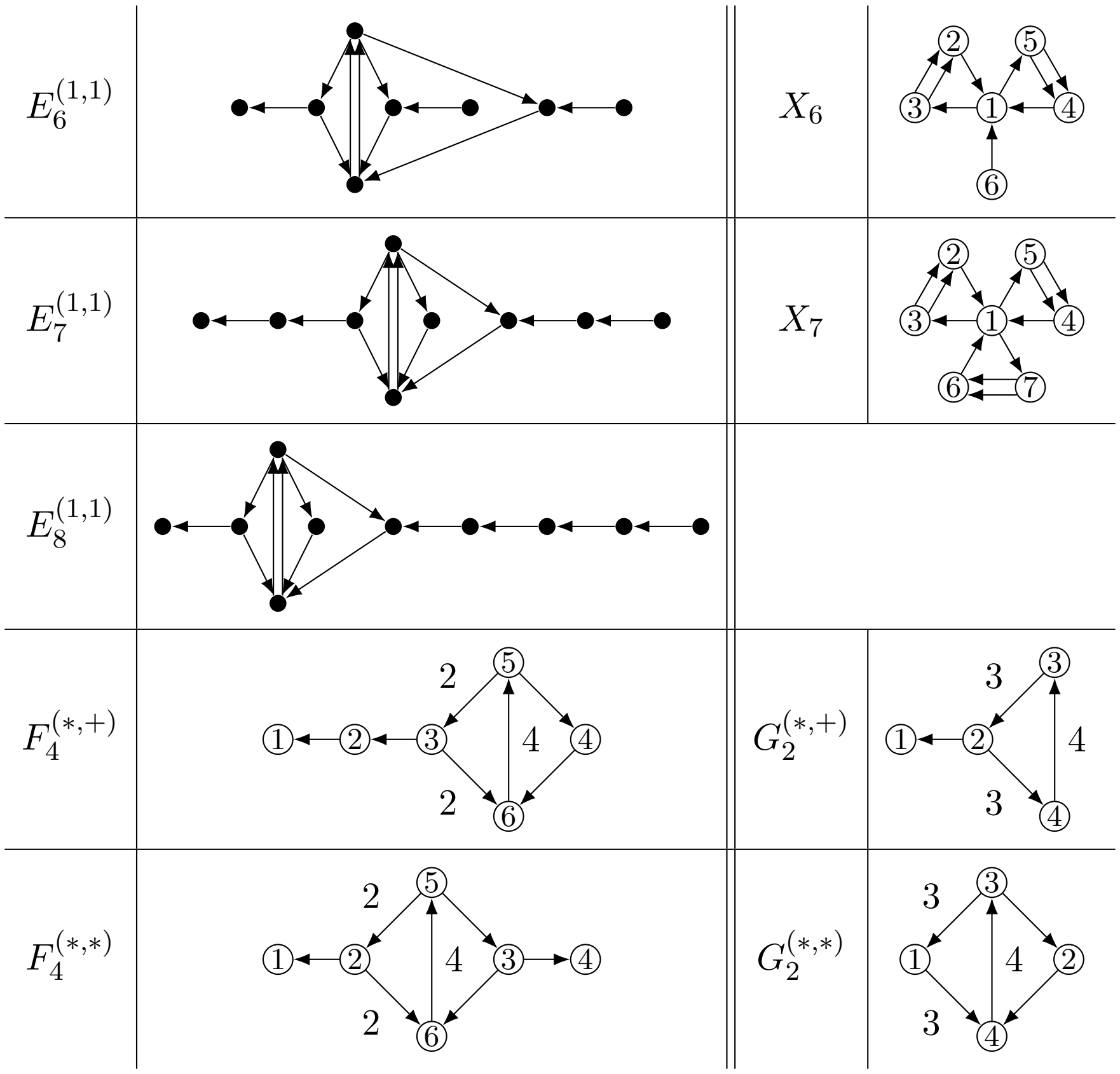

		\begin{theorem}[{\cite{FeST12u,FeST12s}}]\label{thm:classify mutation-finite}
			A connected skew-symmetrizable matrix is mutation-finite if and only if it belongs to one of the following classes:
			\begin{enumerate}
				\item $2\times2$ matrices;
				\item matrices of finite or affine type;
				\item exchange matrices of tagged triangulations of weighted orbifolds;
				\item matrices of the nine exceptional types shown in Figure~\ref{fig:exceptional diagrams}.
			\end{enumerate}
		\end{theorem}
		
	\subsection{$c$-vectors and $g$-fans}
		We define $g$-vectors directly by their mutation rule, without recalling the general definition of cluster algebras. Let $\mathbb{T}_n$ be an $n$-regular tree whose edges are labeled by $1,\ldots,n$ so that the edges incident to each vertex have distinct labels. We write $t\mathrel{\overset{\scriptstyle k}{\rule[2pt]{12pt}{0.4pt}}}t'$ if $t$ and $t'$ are joined by an edge labeled by $k$. Fix an $n\times n$ skew-symmetrizable matrix $B$, a symmetrizer $D$ of $B$, and a vertex $t_0\in\mathbb{T}_n$.
		
		\begin{definition}\label{def:g-seeds}
			For each $t\in\mathbb{T}_n$, we define $n\times n$ integer matrices
			\[
			B_t=(b_{ij;t}),\qquad C_t=(c_{ij;t})=(\mathbf{c}_{1;t},\ldots,\mathbf{c}_{n;t}),\qquad
			G_t=(\mathbf{g}_{1;t},\ldots,\mathbf{g}_{n;t})
			\]
			by the initial conditions
			\[
			B_{t_0}=B,\qquad C_{t_0}=G_{t_0}=I_n
			\]
			and the following mutation rules: Write
			\[
			\widetilde{B}_t=\begin{bmatrix}B_t\\C_t\end{bmatrix}.
			\]
			For $t\mathrel{\overset{\scriptstyle k}{\rule[2pt]{12pt}{0.4pt}}}t'$, we have
			\[
			\widetilde{B}_{t'}=\mu_k(\widetilde{B}_t),
			\]
			and
			\[
			\mathbf{g}_{j;t'}=
			\begin{cases}
				\mathbf{g}_{j;t}&\text{if $j\ne k$},\\
				-\mathbf{g}_{k;t}
				+\sum_{i=1}^n[b_{ik;t}]_+\mathbf{g}_{i;t}
				-\sum_{i=1}^n[c_{ik;t}]_+B\mathbf{e}_i&\text{if $j=k$},
			\end{cases}
			\]
			where $\mathbf{e}_i$ is the $i$th standard basis vector of $\mathbb{Z}^n$. We call $(\widetilde{B}_t,G_t)$ the \emph{$g$-vector seed at $t$}, and call $B_t$, $C_t$, and $G_t$ its \emph{exchange matrix}, \emph{$C$-matrix}, and \emph{$G$-matrix}, respectively. The vectors $\mathbf{c}_{i;t}$ and $\mathbf{g}_{i;t}$ are called \emph{$c$-vectors} and \emph{$g$-vectors}, respectively.
		\end{definition}
		
		These $c$-vectors and $g$-vectors agree with those defined in cluster algebras with principal coefficients \cite{FZ07}. When the initial data need to be specified, we write $C_t^{B;t_0}$ and $G_t^{B;t_0}$, and use the same superscript for their columns. For a word $w$, we also write $C_w$, $G_w$, $\mathbf{c}_{j;w}$ and $\mathbf{g}_{j;w}$ for the matrices and vectors at the vertex reached from $t_0$ along $w$.
		
		By sign-coherence, each column of $C_t$ and each row of $G_t$ has either all entries nonnegative or all entries nonpositive \cite{GHKK18,NZ12}. Moreover, the columns of $G_t$ form a $\mathbb{Z}$-basis of $\mathbb{Z}^n$, and tropical duality \cite[Theorem~1.2 and Remark~2.1]{NZ12} gives
		\begin{equation}\label{eq:dualities}
			DB_t=C_t^{\mathsf T}DBC_t,\qquad G_t^{\mathsf T}DC_t=D.
		\end{equation}
		For $t\mathrel{\overset{\scriptstyle k}{\rule[2pt]{12pt}{0.4pt}}}t'$, choose $\varepsilon\in\{1,-1\}$ such that $\varepsilon\mathbf{c}_{k;t}\ge0$. Then the mutation rule for $C_t$ takes the form
		\begin{equation}\label{eq:c-mutation}
			\mathbf{c}_{k;t'}=-\mathbf{c}_{k;t},\qquad
			\mathbf{c}_{j;t'}=\mathbf{c}_{j;t}+[\varepsilon b_{kj;t}]_+\mathbf{c}_{k;t}
			\quad(j\ne k).
		\end{equation}
		
		The \emph{cluster cone at $t\in\mathbb{T}_n$} is
		\[
		\mathcal{C}_t(B)
		=\left\{\sum_{i=1}^n a_i\mathbf{g}_{i;t}\;\middle|\;a_i\ge0\right\}.
		\]
		The set of cones $\mathcal{C}_t(B)$ for all $t\in\mathbb{T}_n$ and their faces is a simplicial fan \cite{GHKK18}, denoted by $\mathcal{F}(B)$.
		
		\begin{definition}
			The fan $\mathcal{F}(B)$ is called the \emph{$g$-fan} of $B$. Its support is
			\[
			F(B):=|\mathcal{F}(B)|=\bigcup_{t\in\mathbb{T}_n}\mathcal{C}_t(B).
			\]
			We say that $\mathcal{F}(B)$ is \emph{dense} if $\overline{F(B)}=\mathbb{R}^n$.
		\end{definition}
		
		By \eqref{eq:dualities}, we have $G_t^{-1}=D^{-1}C_t^{\mathsf T}D$, and hence
		\begin{equation}\label{eq:cone-membership}
			\mathbf{x}\in\mathcal{C}_t(B)
			\quad\Longleftrightarrow\quad C_t^{\mathsf T}D\mathbf{x}\ge0.
		\end{equation}
		
		We recall the following known results on the density of $g$-fans.
		
		\begin{proposition}\label{prop:known-cluster-density}
			Let $B=(b_{ij})$ be a connected $n\times n$ skew-symmetrizable matrix. Then the following hold.
			\begin{enumerate}
				\item \cite[Theorem~2.27]{Y23}
				If $\mathcal{F}(B)$ is dense, then $B$ is mutation-finite.
				
				\item \cite[Theorem~1.1]{Y23}
				If $B$ is mutation-equivalent to an acyclic matrix, then $\mathcal{F}(B)$ is dense if and only if $B$ is of finite or affine type. In particular, if $n=2$, then $\mathcal{F}(B)$ is dense if and only if $|b_{12}b_{21}|\le4$.
				
				\item \cite[Theorem~1.1]{Y26}
				If $B$ is the exchange matrix of a tagged triangulation of a weighted orbifold, then $\mathcal{F}(B)$ is dense unless the weighted orbifold has empty boundary and exactly one puncture. In this exceptional case, $\overline{F(B)}$ is a closed half-space.
				
				\item \cite[Theorem~5.17]{PY23}
				If $B$ is of type $E_6^{(1,1)}$, $E_7^{(1,1)}$ or $E_8^{(1,1)}$, then $\mathcal{F}(B)$ is dense.
			\end{enumerate}
		\end{proposition}
	
		Cao and Li prove the following projection property in \cite[proof of Theorem~8]{CL20}. Their proof uses a restriction theorem for scattering diagrams due to Muller in the skew-symmetric case \cite[Theorem~33]{Mu16}. For a proof using mutation and row sign-coherence, see \cite[Proposition~4.13]{AY26}.

		\begin{proposition}[{\cite{CL20,Mu16}}]\label{prop:projection}
			Let $B$ be an $n\times n$ skew-symmetrizable matrix, $I$ a nonempty subset of $\{1,\ldots,n\}$, $B_I$ the principal submatrix of $B$ indexed by $I$, and $\pi_I\colon\mathbb{R}^n\to\mathbb{R}^I$ the coordinate projection. For every cluster cone $\sigma$ of $B$, there is a cluster cone $\tau$ of $B_I$ such that $\pi_I(\sigma)\subseteq\tau$. In particular,
			\[
			\pi_I(F(B))\subseteq F(B_I).
			\]
		\end{proposition}

	\subsection{Changing the initial seed}
		To describe how $g$-vectors change when the initial seed is mutated at $k\in\{1,\ldots,n\}$, we define $\eta_k^B\colon\mathbb{R}^n\to\mathbb{R}^n$ by
		\[
		\bigl(\eta_k^B(\mathbf{x})\bigr)_i=
		\begin{cases}
			-x_k&\text{if $i=k$},\\
			x_i+[b_{ik}]_+x_k-b_{ik}[x_k]_-&\text{if $i\ne k$},
		\end{cases}
		\]
		where $\mathbf{x}=(x_1,\ldots,x_n)$. This map is a homeomorphism with inverse $\eta_k^{\mu_k(B)}$. It is linear on each of the half-spaces $x_k\ge0$ and $x_k\le0$, and satisfies $\eta_k^B(\mathbb{Z}^n)=\mathbb{Z}^n$.
		
		Let $t_0\mathrel{\overset{\scriptstyle k}{\rule[2pt]{12pt}{0.4pt}}}t_1$. The initial-seed mutation formula \cite[Proposition~4.2]{NZ12}, together with sign-coherence \cite{GHKK18}, gives
		\[
		\mathbf{g}_{j;t}^{\mu_k(B);t_1}
		=\eta_k^B\bigl(\mathbf{g}_{j;t}^{B;t_0}\bigr)
		\qquad(t\in\mathbb{T}_n,\ 1\le j\le n).
		\]
		Since each cluster cone lies in one of the half-spaces $x_k\ge0$ or $x_k\le0$ by row sign-coherence of $G_t$, $\eta_k^B$ is linear on each cluster cone and sends it to the corresponding cluster cone of $\mu_k(B)$. In particular,
		\begin{equation}\label{eq:fan-transport}
			\eta_k^B(F(B))=F(\mu_k(B)),\qquad
			\eta_k^B\bigl(\overline{F(B)}\bigr)=\overline{F(\mu_k(B))}.
		\end{equation}
		Therefore, density of the $g$-fan is invariant under mutation.
		
		For a word $w=(k_1,\ldots,k_\ell)$ in $\{1,\ldots,n\}$, we write $w_r=(k_1,\ldots,k_r)$ for $0\le r\le\ell$, with $w_0=\varnothing$, and define
		\[
		\eta_w^B=
		\eta_{k_\ell}^{B_{w_{\ell-1}}}\circ\cdots\circ\eta_{k_1}^B,
		\qquad \eta_{\varnothing}^B=\id.
		\]
		By \eqref{eq:fan-transport}, this map sends $F(B)$ onto $F(B_w)$ and $\overline{F(B)}$ onto $\overline{F(B_w)}$.
		
		The following proposition allows us to work with one matrix for each diagram.
		
		\begin{proposition}\label{prop:diagonal}
			Let $L$ be a positive diagonal matrix such that $B'=LBL^{-1}$ has integer entries. Then
			\[
			\mathcal{F}(B')=\{L\sigma\mid\sigma\in\mathcal{F}(B)\}.
			\]
			In particular, density of the $g$-fan depends only on $\mathcal{D}(B)$.
		\end{proposition}
		
		\begin{proof}
			Write $L=\diag(\ell_1,\ldots,\ell_n)$ and use primes for the matrices with initial exchange matrix $B'$. Since $[a u]_+=a[u]_+$ for $a>0$, the mutation rules in Definition~\ref{def:g-seeds} give, by induction,
			\[
			B'_t=LB_tL^{-1},\qquad C'_t=LC_tL^{-1},\qquad G'_t=LG_tL^{-1}.
			\]
			In particular, $\mathbf{g}'_{j;t}=\ell_j^{-1}L\mathbf{g}_{j;t}$, and hence $\mathcal{C}_t(B')=L\mathcal{C}_t(B)$. The assertion about density follows since any two exchange matrices with the same labeled diagram are conjugate by a positive diagonal matrix \cite[Proposition~7.5]{Re14}.
		\end{proof}
		
		We next consider mutation sequences that return to the initial matrix up to relabeling. Let $S_n$ denote the symmetric group on $\{1,\ldots,n\}$. For $\pi\in S_n$, let $P_\pi$ be the permutation matrix defined by
		\[
		(P_\pi\mathbf{x})_i=x_{\pi(i)}.
		\]
		Relabeling in the order $(\pi(1),\ldots,\pi(n))$ sends $B$ to $P_\pi BP_\pi^{-1}$ and each cone $\sigma\in\mathcal{F}(B)$ to $P_\pi\sigma$.
		
		\begin{definition}
			Let $w$ be a word in $\{1,\ldots,n\}$ and $\pi\in S_n$. If $P_\pi B_wP_\pi^{-1}=B$, then we call $P_\pi\circ\eta_w^B$ a \emph{mutation loop}.
		\end{definition}
		
		By \eqref{eq:fan-transport} and the properties of $\eta_k^B$ and $P_\pi$, every mutation loop $\gamma$ is a homeomorphism of $\mathbb{R}^n$ satisfying
		\[
		\gamma(F(B))=F(B),\qquad
		\gamma\bigl(\overline{F(B)}\bigr)=\overline{F(B)},\qquad
		\gamma(\mathbb{Z}^n)=\mathbb{Z}^n.
		\]
		We will use these properties without further mention.
		
		The following lemma will be used in the proof of Theorem~\ref{thm:jacobian-classification}.
		
		\begin{lemma}\label{lem:two-fans-mutation}
			Let $B$ be an $n\times n$ skew-symmetrizable matrix. Density of the set $F(B)\cup\bigl(-F(-B)\bigr)$ in $\mathbb{R}^n$ is invariant under mutation and relabeling.
		\end{lemma}
		
		\begin{proof}
			For $k\in\{1,\ldots,n\}$ and $\mathbf{x}\in\mathbb{R}^n$, the mutation formulas give
			\[
			\mu_k(-B)=-\mu_k(B),\qquad
			\eta_k^B(-\mathbf{x})=-\eta_k^{-B}(\mathbf{x}).
			\]
			Together with \eqref{eq:fan-transport}, these equalities give
			\[
			\eta_k^B\bigl(F(B)\cup(-F(-B))\bigr)
			=F(\mu_k(B))\cup\bigl(-F(-\mu_k(B))\bigr).
			\]
			Since $\eta_k^B$ is a homeomorphism, density is invariant under mutation. Relabeling also preserves density since it acts on both sets by the same permutation matrix.
		\end{proof}
	
	\subsection{Jacobian algebras and their $g$-fans}\label{sec:jacobian-prelim}
		Let $K$ be a field and $A$ a finite-dimensional $K$-algebra. We denote by $\proj A$ the category of finitely generated projective left $A$-modules and by $K^b(\proj A)$ its bounded homotopy category. Let $P_1,\ldots,P_n$ be representatives of the isomorphism classes of indecomposable objects in $\proj A$. We identify $K_0(\proj A)$ with $\mathbb{Z}^n$ by $[P_i]=\mathbf{e}_i$.
		
		A complex $P=(P^{-1}\to P^0)$ in $K^b(\proj A)$, concentrated in degrees $-1$ and $0$, is called \emph{two-term presilting} if
		\[
		\Hom_{K^b(\proj A)}(P,P[i])=0
		\qquad(i>0).
		\]
		In addition, it is called \emph{two-term silting} if it generates $K^b(\proj A)$ as a thick subcategory. Its \emph{$g$-vector} is
		\[
		\mathbf{g}_A(P)=[P^0]-[P^{-1}]\in K_0(\proj A)\cong\mathbb{Z}^n.
		\]
		The cones spanned by the $g$-vectors of the indecomposable direct summands of basic two-term silting complexes, together with their faces, form a simplicial fan \cite{AIR14,DIJ19}, denoted by $\mathcal{F}(A)$.
		
		\begin{definition}
		The fan $\mathcal{F}(A)$ is called the \emph{$g$-fan} of $A$. We say that $A$ is \emph{$g$-tame} if $\overline{F(A)}=\mathbb{R}^n$, where $F(A)=|\mathcal{F}(A)|$ is its support.
		\end{definition}
		
		Let $Q$ be a finite quiver without loops or $2$-cycles. We recall the basic definitions for quivers with potentials, using the conventions of \cite{DWZ08}. A \emph{potential} on $Q$ is a possibly infinite linear combination of cyclic paths of positive length, considered up to cyclic equivalence. For a potential $W$ on $Q$, the \emph{Jacobian algebra} $J(Q,W)$ is the quotient of the completed path algebra by the closure of the ideal generated by the cyclic derivatives of $W$, where the completion and closure are taken with respect to the arrow ideal. We call $W$ \emph{non-degenerate} if there are no $2$-cycles in the quiver obtained after any finite sequence of reduced mutations of quivers with potentials. The \emph{exchange matrix} of $Q$ is $B=(b_{ij})$, where $b_{ij}$ is the number of arrows $j\to i$ minus the number of arrows $i\to j$.
		
		Suppose that $A=J(Q,W)$ is finite dimensional, and index its indecomposable projectives by the vertices of $Q$. Let $\overline{K}$ be an algebraic closure of $K$, and let $\overline{W}$ denote $W$ viewed over $\overline{K}$. Modulo each power of the arrow ideal, taking the quotient by the cyclic derivatives of $W$ commutes with scalar extension. Since these truncated quotients stabilize, we obtain
		\[
		\overline{A}:=\overline{K}\otimes_K A
		\cong J_{\overline{K}}(Q,\overline{W}).
		\]
		Moreover, premutation commutes with scalar extension, and a splitting into trivial and reduced parts over $K$ extends to one over $\overline{K}$ \cite[Sections~4--5]{DWZ08}. Thus $\overline{W}$ is non-degenerate whenever $W$ is non-degenerate.
		
		Every simple $A$-module is one-dimensional over $K$ and hence remains simple after extension of scalars to $\overline{K}$. It follows from \cite[Section~2.4]{IK24} that scalar extension preserves indecomposable projectives and identifies the two-term silting posets of $A$ and $\overline{A}$, and hence their mutation graphs. With the projective bases indexed by the vertices of $Q$, corresponding indecomposable summands have the same $g$-vectors. Thus $\mathcal{F}(A)=\mathcal{F}(\overline{A})$.
		
		After extending scalars to $\overline{K}$, we obtain the following inclusion from the results of \cite[Corollary~4.8]{AIR14}, \cite[Theorem~6.3]{FK10} and \cite[Corollary~3.5]{CIKLFP13}.

		\begin{proposition}[{cf.~\cite[Theorem~5.5]{PY23}}]\label{prop:cluster-jacobian}
			Let $B$ be the exchange matrix of $Q$ and $W$ a non-degenerate potential on $Q$ such that $A=J(Q,W)$ is finite dimensional. Then
			\[
			F(B)\cup\bigl(-F(-B)\bigr)\subseteq F(A).
			\]
			In particular, if this union is dense in $\mathbb{R}^n$, then $A$ is $g$-tame.
		\end{proposition}
		
		Applying \cite[Theorem~5.13 and Corollary~5.14]{PY23} over $\overline{K}$ gives the following classification of $g$-tame Jacobian algebras except for types $X_6$ and $X_7$.
		
		\begin{proposition}[{\cite{PY23}}]
			\label{prop:known-jacobian-density}
			Let $Q$ be a finite connected quiver without loops or $2$-cycles, and $W$ a non-degenerate potential such that $J(Q,W)$ is finite dimensional. Suppose that $Q$ is of neither type $X_6$ nor $X_7$. Then $J(Q,W)$ is $g$-tame if and only if $Q$ is mutation-finite and is not a quiver with two vertices and at least three parallel arrows.
		\end{proposition}

\section{Tools for proving density}\label{sec:tools}
	\subsection{A height reduction criterion}
		In this section, we give a criterion for a closed subset of $\mathbb{R}^n$ to equal $\mathbb{R}^n$. We will use this criterion in Sections~\ref{sec:gplus}--\ref{sec:x7}.
		
		\begin{definition}
			Let $S\subseteq\mathbb{R}^n$. A \emph{height reduction datum} for $S$ is a tuple $(h,T,\Gamma)$ consisting of
			\begin{itemize}
				\item a function $h:\mathbb{R}^n\to\mathbb{R}$;
				\item a subset $T\subseteq\mathbb{R}^n$;
				\item a group $\Gamma$ of homeomorphisms of $\mathbb{R}^n$,
			\end{itemize}
			satisfying the following conditions:
			\begin{enumerate}
				\item[(H1)] We have $T\subseteq S$, and every $\gamma\in\Gamma$ satisfies $\gamma(S)=S$ and $\gamma(\mathbb{Z}^n)=\mathbb{Z}^n$.
				\item[(H2)] For every $\mathbf{x}\in\mathbb{Z}^n\setminus T$, $h(\mathbf{x})$ is a positive integer.
				\item[(H3)] For every $\mathbf{x}\in\mathbb{Z}^n\setminus T$, there is $\gamma\in\Gamma$ such that either $\gamma(\mathbf{x})\in T$ or $h(\gamma(\mathbf{x}))<h(\mathbf{x})$.
			\end{enumerate}
			We call $h$ a \emph{height function}.
		\end{definition}
		
		In our applications, we verify the reduction condition using an explicit subset $T\subseteq S$, without requiring an explicit description of $S$ itself.
		
		\begin{theorem}\label{thm:criterion}
			Let $S\subseteq\mathbb{R}^n$ be closed and stable under nonnegative scaling. If there is a height reduction datum for $S$, then $S=\mathbb{R}^n$.
		\end{theorem}
		
		\begin{proof}
			Let $(h,T,\Gamma)$ be a height reduction datum for $S$. Suppose that $\mathbb{Z}^n\setminus S\ne\varnothing$. Since $T\subseteq S$, (H2) allows us to choose $\mathbf{x}\in\mathbb{Z}^n\setminus S$ with minimum height. By (H1), every image of $\mathbf{x}$ under $\Gamma$ belongs to $\mathbb{Z}^n\setminus S$ and hence lies outside $T$. Thus (H3) gives $\gamma\in\Gamma$ such that $h(\gamma(\mathbf{x}))<h(\mathbf{x})$, contradicting the choice of $\mathbf{x}$. Therefore, $\mathbb{Z}^n\subseteq S$. Since $S$ is stable under nonnegative scaling, it contains $\mathbb{Q}^n$, and hence $S=\mathbb{R}^n$ by closedness.
		\end{proof}
		
		In Sections~\ref{sec:gplus}--\ref{sec:x7}, we use an auxiliary set $N\subseteq\mathbb{R}^n$ to verify (H3) in two steps. First, for every $\mathbf{x}\in\mathbb{Z}^n\setminus T$, we find $\gamma\in\Gamma$ such that either $\gamma(\mathbf{x})\in T$, or
		\[
		\gamma(\mathbf{x})\in N,
		\qquad
		h(\gamma(\mathbf{x}))=h(\mathbf{x}).
		\]
		Next, for every $\mathbf{y}\in N\cap(\mathbb{Z}^n\setminus T)$, we find $\delta\in\Gamma$ such that
		\[
		\delta(\mathbf{y})\in T
		\quad\text{or}\quad
		h(\delta(\mathbf{y}))<h(\mathbf{y}).
		\]
		Since $\delta\circ\gamma\in\Gamma$, these two steps give (H3).
	
	\subsection{A rank-two lemma}\label{sec:rank2}
		To move lattice points into the auxiliary sets $N$ without changing their height, we use mutation loops whose action on a pair of coordinates is given by the map $\varphi$ below. For $(x_1,x_2)\in\mathbb{R}^2$, we define
		\[
		\mathfrak{m}(x_1,x_2)=\max\{x_1+x_2,-x_1-x_2,x_1-x_2\},
		\qquad
		\varphi(x_1,x_2)=(x_2+2[x_1]_-,-x_1).
		\]
		The map $\varphi$ is a homeomorphism with inverse
		\[
		\varphi^{-1}(x_1,x_2)=(-x_2,x_1+2[x_2]_+).
		\]
		
		\begin{lemma}\label{lem:Kronecker}
			We have $\mathfrak{m}\ge0$, $\mathfrak{m}\circ\varphi=\mathfrak{m}$, and
			\[
			\mathfrak{m}(x_1,x_2)=0
			\quad\Longleftrightarrow\quad
			(x_1,x_2)=(-a,a)\text{ for some }a\in\mathbb{R}_{\ge0}.
			\]
			For every $(x_1,x_2)\in\mathbb{R}^2$ with $\mathfrak{m}(x_1,x_2)>0$, there are $k\in\mathbb{Z}$ and $a,b\in\mathbb{R}_{\ge0}$ such that
			\[
			\varphi^k(x_1,x_2)=(-a,-b),\qquad a+b=\mathfrak{m}(x_1,x_2).
			\]
		\end{lemma}
		
		\begin{proof}
			The first three assertions follow directly from the definitions. Suppose that $\mathfrak{m}(x_1,x_2)>0$. If $x_1,x_2\le0$, then there is nothing to prove. If $x_1>0$, then
			\[
			\varphi(x_1,x_2)=(x_2,-x_1).
			\]
			This belongs to $\mathbb{R}_{\le0}^2$ when $x_2\le0$. When $x_2>0$, we have $\varphi^2(x_1,x_2)=(-x_1,-x_2)\in\mathbb{R}_{\le0}^2$.
			
			It remains to consider $x_1\le0<x_2$. We set $s=x_1+x_2$. Then $\mathfrak{m}(x_1,x_2)=|s|>0$, and
			\[
			\varphi(x_1,x_2)=(x_1+s,x_2-s),\qquad
			\varphi^{-1}(x_1,x_2)=(x_1-s,x_2+s).
			\]
			Then the sum of their coordinates remains $s$. If $s>0$, then we repeatedly apply $\varphi$ until the first coordinate becomes positive, and hence the preceding case applies. If $s<0$, then we repeatedly apply $\varphi^{-1}$ until the second coordinate becomes nonpositive, and hence the resulting pair belongs to $\mathbb{R}_{\le0}^2$.
			
			Finally, $\mathfrak{m}(-a,-b)=a+b$ for $a,b\ge0$. Since $\mathfrak{m}\circ\varphi=\mathfrak{m}$, this gives the required equality.
		\end{proof}
		
		By Lemma~\ref{lem:Kronecker}, for each $(x_1,x_2)\in\mathbb{R}^2$ with $\mathfrak{m}(x_1,x_2)>0$, we can fix an integer $k(x_1,x_2)$ such that
		\begin{equation}\label{eq:normalization}
			\varphi^{k(x_1,x_2)}(x_1,x_2)\in\mathbb{R}_{\le0}^2,
			\qquad
			\mathfrak{m}\bigl(\varphi^{k(x_1,x_2)}(x_1,x_2)\bigr)=\mathfrak{m}(x_1,x_2).
		\end{equation}
	
	\subsection{Regions in the closure}
		To construct the sets $T$ and show that $T\subseteq S$, we use the following criterion for a half-space to lie in $\overline{F(B)}$. Throughout this subsection, we assume that $n\ge 2$ and write $B_{\widehat{k}}$ for the principal submatrix obtained by deleting the $k$th row and column of $B$. The criterion applies when the vertex $k$ is a \emph{sink} of $B$, meaning that $B\mathbf{e}_k\le 0$.
		
		\begin{lemma}\label{lem:sink}
			Let $k$ be a sink of $B$. If $\mathcal{F}(B_{\widehat{k}})$ is dense, then
			\[
			\{\mathbf{x}\in\mathbb{R}^n\mid x_k\ge0\}
			\subseteq\overline{F(B)}.
			\]
		\end{lemma}
		
		\begin{proof}
			Let $I=\{1,\ldots,n\}\setminus\{k\}$ and $\iota:\mathbb{R}^{I}\to\mathbb{R}^n$ be the coordinate inclusion with $k$th coordinate zero. For a word $w$ in $I$, we write $\bar{C}_w$ and $\bar{G}_w$ for the $C$- and $G$-matrices for $B_{\widehat{k}}$, retaining the indices in $I$. We first show that
			\[
			\mathbf{c}_{k;w}=\mathbf{e}_k,
			\qquad
			\mathbf{c}_{j;w}=\iota(\bar{\mathbf{c}}_{j;w})
			\quad(j\in I).
			\]
			The matrix mutation formula shows that deleting the $k$th row and column commutes with mutations in $I$. The same formula shows that the $c$-vectors indexed by $I$ have zero $k$th coordinate and that their remaining coordinates are those for $B_{\widehat{k}}$. This gives the second equality.
			
			We prove the first equality by induction on the length of $w$. It holds for the empty word. Suppose that it holds for $w$, and let the next mutation be at $j\in I$. Choose $\varepsilon\in\{1,-1\}$ such that $\varepsilon\mathbf{c}_{j;w}\ge0$. By \eqref{eq:dualities} and the induction hypothesis, we have
			\[
			\varepsilon d_j b_{jk;w}
			=(\varepsilon\mathbf{c}_{j;w})^{\mathsf T}
			DB\mathbf{e}_k\le0,
			\]
			where the inequality follows from $B\mathbf{e}_k\le0$. Thus $[\varepsilon b_{jk;w}]_+=0$, and hence \eqref{eq:c-mutation} leaves $\mathbf{c}_{k;w}$ unchanged. This proves the first equality.
			
			By tropical duality \eqref{eq:dualities} for $B$ and $B_{\widehat{k}}$, these equalities give
			\[
			\mathbf{g}_{k;w}=\mathbf{e}_k,
			\qquad
			\mathbf{g}_{j;w}=\iota(\bar{\mathbf{g}}_{j;w})
			\quad(j\in I).
			\]
			Therefore, every cluster cone $\sigma$ of $B_{\widehat{k}}$ gives a cluster cone
			\[
			\iota(\sigma)+\mathbb{R}_{\ge0}\mathbf{e}_k
			\]
			of $B$. Since $\mathcal{F}(B_{\widehat{k}})$ is dense, the union of these cones is dense in $\{\mathbf{x}\in\mathbb{R}^n\mid x_k\ge0\}$.
		\end{proof}
		
		To apply the lemma after a sequence of mutations, we pull the corresponding coordinate half-space back to the initial coordinates. Thus, for a word $w$ in $\{1,\ldots,n\}$ and $k\in\{1,\ldots,n\}$, we set
		\[
		E(w,k)=\{\mathbf{x}\in\mathbb{R}^n
		\mid (\eta_w^B(\mathbf{x}))_k\ge 0\}.
		\]
		
		\begin{corollary}\label{cor:sink-region}
			If $k$ is a sink of $B_w$ and $(B_w)_{\widehat{k}}$ is mutation-equivalent to an acyclic matrix of affine type, then $E(w,k)\subseteq\overline{F(B)}$.
		\end{corollary}
		
		\begin{proof}
			Since the $g$-fan of an acyclic matrix of affine type is dense by \cite[Corollaries~1.3 and~4.9]{RS18}, $\mathcal{F}((B_w)_{\widehat{k}})$ is dense by \eqref{eq:fan-transport}. Applying Lemma~\ref{lem:sink} to $B_w$ gives
			\[
			\{\mathbf{y}\in\mathbb{R}^n\mid y_k\ge0\}
			\subseteq\overline{F(B_w)}.
			\]
			Taking the inverse image under $\eta_w^B$ gives the assertion.
		\end{proof}

\addtocontents{toc}{\protect\setcounter{tocdepth}{1}}

\section{Type \texorpdfstring{$G_2^{(\ast,+)}$}{G2(*,+)}}\label{sec:gplus}
	We consider the skew-symmetrizable matrix
	\[
	B=\begin{bmatrix}
		0&1&0&0\\
		-1&0&3&-3\\
		0&-1&0&2\\
		0&1&-2&0
	\end{bmatrix}
	\]
	of type $G_2^{(\ast,+)}$. We construct a height reduction datum $(h,T,\Gamma)$ for $S=\overline{F(B)}$.
	
	\subsection{The function $h$ and the set $N$}
		For $\mathbf{x}=(x_1,x_2,x_3,x_4)\in\mathbb{R}^4$, we define
		\[
		h(\mathbf{x})=\mathfrak{m}(x_3,x_4),
		\qquad
		N=\{\mathbf{x}\in\mathbb{R}^4\mid x_3\le0,\ x_4\le0\}.
		\]
		We consider the mutation loop
		\[
		\gamma=P_{(3\,4)}\circ\eta_3^B,
		\]
		that is, $\gamma(\mathbf{x})=(x_1,x_2+3[x_3]_+,x_4+2[x_3]_-,-x_3)$. By \eqref{eq:normalization}, if $h(\mathbf{x})>0$, then
		\begin{equation}\label{gp:eq:normalization}
			\gamma^{k(x_3,x_4)}(\mathbf{x})\in N,
			\qquad h\bigl(\gamma^{k(x_3,x_4)}(\mathbf{x})\bigr)=h(\mathbf{x}).
		\end{equation}
	
	\subsection{The set $T$}
		For words $w_i$ and vertices $k_i$ defined by
		\[
		\begin{aligned}
			w_1&=(1,2,3,2,4,1,3,2,3), & k_1&=4,\\
			w_2&=(4,2,4,3),           & k_2&=3,\\
			w_3&=(1,4,2,3),           & k_3&=4,\\
			w_4&=(1,2,4,2,3,4,1,2,3), & k_4&=4,
		\end{aligned}
		\]
		we set
		\[
		E_i:=E(w_i,k_i)=\{\mathbf{x}\in\mathbb{R}^4\mid(\eta_{w_i}^B(\mathbf{x}))_{k_i}\ge0\}.
		\]
		We define
		\[
		T=\{\mathbf{x}\in\mathbb{R}^4\mid x_1\ge0\}\cup h^{-1}(0)\cup\bigcup_{i=1}^4 E_i\cup\mathbb{R}_{\le0}^4.
		\]
		
		\begin{proposition}\label{gp:prop:terminal}
			We have $T\subseteq S$.
		\end{proposition}
		
		\begin{proof}
			Let $\mathbf{x}=(x_1,x_2,x_3,x_4)\in\mathbb{R}^4$. First, suppose that $x_1\ge0$. Retaining the indices $2,3,4$ for $B_{\widehat{1}}$, we obtain
			\[
			\mu_3\mu_2(B_{\widehat{1}})=
			\begin{bmatrix}0&3&0\\-1&0&1\\0&-1&0\end{bmatrix},
			\]
			which is an acyclic matrix of affine type $G_2^{(1)}$. Since $1$ is a sink of $B$, Corollary~\ref{cor:sink-region} gives $\mathbf{x}\in S$.
			
			Next, suppose that $h(\mathbf{x})=0$. By Lemma~\ref{lem:Kronecker}, we have $\mathbf{x}=(x_1,x_2,-a,a)$ for some $a\in\mathbb{R}_{\ge0}$. If $x_1\ge0$, then the above applies. Otherwise, we write $x_1=-c$ for some $c\in\mathbb{R}_{>0}$. Computing the mutation loops
			\[
			\zeta_1=P_{(3\,4)}\circ\eta_{(1,2,4,2,3,4,2)}^B,
			\qquad
			\zeta_2=P_{(3\,4)}\circ\eta_{(2,4,2,3,4,2,1)}^B
			\]
			gives
			\[
			(\zeta_1(\mathbf{x}))_1=c-2[c-x_2]_+,\qquad 	(\zeta_2(\mathbf{x}))_1=c-2[x_2]_+.
			\]
			Then $(\zeta_1(\mathbf{x}))_1\ge0$ if $x_2\ge c/2$, and $(\zeta_2(\mathbf{x}))_1\ge0$ if $x_2\le c/2$. By the first case, $\zeta_1(\mathbf{x})\in S$ or $\zeta_2(\mathbf{x})\in S$. Since $\zeta_1$ and $\zeta_2$ are homeomorphisms preserving $S$, we obtain $\mathbf{x}\in S$. This gives $h^{-1}(0)\subseteq S$.
			
			To show that $E_i\subseteq S$ for each $i$, we consider the following matrices for $\varepsilon\in\{1,-1\}$:
			\[
			B^{(\varepsilon)}=
			\begin{bmatrix}
				0&2\varepsilon&-3\varepsilon&0\\
				-2\varepsilon&0&3\varepsilon&0\\
				\varepsilon&-\varepsilon&0&-1\\
				0&0&1&0
			\end{bmatrix}.
			\]
			Then $B_{w_1}=B_{w_4}=P_{(3\,4)}B_{w_2}P_{(3\,4)}^{-1}=B^{(1)}$ and $B_{w_3}=B^{(-1)}$. Moreover, $4$ is a sink of $B^{(\varepsilon)}$ and
			\[
			\mu_1\mu_3((B^{(\varepsilon)})_{\widehat{4}})=\begin{bmatrix}
				0&\varepsilon&-3\varepsilon\\
				-\varepsilon&0&0\\
				\varepsilon&0&0
			\end{bmatrix}
			\]
			is an acyclic matrix of affine type $G_2^{(1)}$. Therefore, $k_i$ is a sink of $B_{w_i}$ and $(B_{w_i})_{\widehat{k_i}}$ is mutation-equivalent to an acyclic matrix of affine type. Corollary~\ref{cor:sink-region} gives $E_i\subseteq S$.
			
			Finally, for $w=(2,4,2,3,4,2,1)$, we obtain
			\[
			G_w=(-\mathbf{e}_1,-\mathbf{e}_2,-\mathbf{e}_4,-\mathbf{e}_3).
			\]
			Thus $\mathbb{R}^4_{\le0}$ is a cluster cone of $B$, and hence is contained in $S$.
		\end{proof}
	
	\subsection{The group $\Gamma$}
		For the mutation loops
		\[
		\delta_1=P_{(1\,2)}\circ\eta_{(1,4,2,4,3,1,4)}^B,
		\qquad
		\delta_2=P_{(1\,2)(3\,4)}\circ\eta_{(1,2,4,2,1,3,4,1)}^B,
		\]
		we define
		\[
		\Gamma=\langle\gamma,\delta_1,\delta_2\rangle.
		\]
		Since the generators are mutation loops, every element of $\Gamma$ is a homeomorphism preserving $S$ and $\mathbb{Z}^4$.
		
		\begin{lemma}\label{gp:lem:cover}
			For every $\mathbf{x}\in N\setminus T$, there is $\delta\in\Gamma$ such that
			\[
			\delta(\mathbf{x})\in T
			\quad\text{or}\quad
			h(\delta(\mathbf{x}))<h(\mathbf{x}).
			\]
		\end{lemma}
		
		The proof is given in Appendix~\ref{app:proofs}.
		
		\begin{proposition}\label{gp:prop:density}
			The $g$-fan of type $G_2^{(\ast,+)}$ is dense.
		\end{proposition}
		
		\begin{proof}
			By \eqref{eq:fan-transport} and Proposition~\ref{prop:diagonal}, it suffices to prove $S=\overline{F(B)}=\mathbb{R}^4$. We show that $(h,T,\Gamma)$ is a height reduction datum for $S$. Condition~(H1) follows from Proposition~\ref{gp:prop:terminal} and the fact that the generators of $\Gamma$ are mutation loops. Since $h(\mathbb{Z}^4)\subseteq\mathbb{Z}_{\ge0}$ and $h^{-1}(0)\subseteq T$, (H2) holds. Condition~(H3) follows from \eqref{gp:eq:normalization} and Lemma~\ref{gp:lem:cover}. Since $S$ is closed and stable under nonnegative scaling, Theorem~\ref{thm:criterion} gives $S=\mathbb{R}^4$.
		\end{proof}

\section{Types \texorpdfstring{$F_4^{(\ast,+)}$}{F4(*,+)} and \texorpdfstring{$F_4^{(\ast,\ast)}$}{F4(*,*)}}\label{f:sec:f4}
	We consider the skew-symmetrizable matrices
	\[
	B_+=
	\begin{bmatrix}
		0&1&0&0&0&0\\
		-1&0&1&0&0&0\\
		0&-1&0&0&2&-2\\
		0&0&0&0&1&-1\\
		0&0&-1&-1&0&2\\
		0&0&1&1&-2&0
	\end{bmatrix},
	\qquad
	B_\ast=
	\begin{bmatrix}
		0&1&0&0&0&0\\
		-1&0&0&0&2&-2\\
		0&0&0&-1&1&-1\\
		0&0&1&0&0&0\\
		0&-1&-1&0&0&2\\
		0&1&1&0&-2&0
	\end{bmatrix}
	\]
	of types $F_4^{(\ast,+)}$ and $F_4^{(\ast,\ast)}$, respectively. For either choice of $B$, we construct a height reduction datum $(h,T,\Gamma)$ for $S=\overline{F(B)}$.
	
	\subsection{The function $h$ and the set $N$}
		For $\mathbf{x}=(x_1,\ldots,x_6)\in\mathbb{R}^6$, we define
		\[
		h(\mathbf{x})=\mathfrak{m}(x_5,x_6),
		\qquad
		N=\{\mathbf{x}\in\mathbb{R}^6\mid x_5\le0,\ x_6\le0\}.
		\]
		We consider the mutation loop
		\[
		\gamma=P_{(5\,6)}\circ\eta_5^B.
		\]
		In particular, $(\gamma(\mathbf{x}))_5=x_6+2[x_5]_-$ and $(\gamma(\mathbf{x}))_6=-x_5$. By \eqref{eq:normalization}, if $h(\mathbf{x})>0$, then
		\begin{equation}\label{f:eq:normalization}
			\gamma^{k(x_5,x_6)}(\mathbf{x})\in N,
			\qquad h\bigl(\gamma^{k(x_5,x_6)}(\mathbf{x})\bigr)=h(\mathbf{x}).
		\end{equation}
	
	\subsection{The set $T$}
		We define the regions $E_1,\ldots,E_\ell$ using Table~1 for $B=B_+$ and Table~2 for $B=B_\ast$, where $\ell=10$ and $14$, respectively. Each row $(w,k,d)$ specifies the region
		\[
		E(w,k)=\{\mathbf{x}\in\mathbb{R}^6
		\mid (\eta_w^B(\mathbf{x}))_k\ge0\}.
		\]
		The word $d$ gives a sequence of mutations taking $(B_w)_{\widehat{k}}$ to an acyclic matrix of affine type. To show that $h^{-1}(0)\subseteq S$, we also use the regions $Z_1,Z_2,Z_3$ defined by the last three rows of Table~1 for $B=B_+$. For $B=B_\ast$, we set $Z_1=E_2$ and $Z_2=E_4$.
		
		We define
		\[
		T=h^{-1}(0)\cup\bigcup_{i=1}^{\ell}E_i\cup
        \begin{cases}
            \{\mathbf{x}\in\mathbb{R}^6\mid x_1\ge0\}&\text{if $B=B_+$},\\
            \{\mathbf{x}\in\mathbb{R}^6\mid x_4\ge0\}&\text{if $B=B_\ast$}.
        \end{cases}
		\]
		
		\begin{table}[htbp]
			\renewcommand{\arraystretch}{1.1}
			\begin{tabular}{c|l|c|l}
				$E(w,k)$ & $w$ & $k$ & $d$ \\
				\hline\hline
				$E_{1}$ & $(6,3,5,4)$ & $5$ & $(3,4,3)$ \\
				$E_{2}$ & $(3,6,3,4,5)$ & $5$ & $(3,4,3)$ \\
				$E_{3}$ & $(1,2,6,3,5,4)$ & $6$ & $(3,4,3)$ \\
				$E_{4}$ & $(1,2,6,3,4,6)$ & $4$ & $(3,6,3)$ \\
				$E_{5}$ & $(2,3,6,2,3,5,4)$ & $6$ & $(2,4,1)$ \\
				$E_{6}$ & $(2,1,3,5,6,1,4,6)$ & $4$ & $(1,6,2)$ \\
				$E_{7}$ & $(2,1,3,6,1,3,5,4)$ & $6$ & $(3,1,4,1)$ \\
				$E_{8}$ & $(2,3,6,3,5,2,4,5)$ & $4$ & $(3,2,5,2)$ \\
				$E_{9}$ & $(2,6,3,5,2,3,6,4)$ & $5$ & $(2,4,1)$ \\
				$E_{10}$ & $(2,1,3,6,3,5,1,4,5)$ & $4$ & $(1,5,2)$ \\
				\hline
				$Z_{1}$ & $(1,2)$ & $1$ & $(3,4,6,2,4)$ \\
				$Z_{2}$ & $(2,3,5,1,6,3)$ & $2$ & $(4,6,3,4)$ \\
				$Z_{3}$ & $(3,5,2,6,3,1)$ & $1$ & $(4,6,3,4)$ \\
			\end{tabular}
			\caption{Words for type $F_4^{(\ast,+)}$. The word $d$ is applied after deleting $k$, with the original indices.}
			\label{f:tab:+E}
		\end{table}
		
		\begin{table}[htbp]
			\renewcommand{\arraystretch}{1.1}
			\begin{tabular}{c|l|c|l}
				$E(w,k)$ & $w$ & $k$ & $d$ \\
				\hline\hline
				$E_{1}$ & $\varnothing$ & $1$ & $(3,2,5,4)$ \\
				$E_{2}$ & $(4,3,5,6)$ & $4$ & $(6,2,3,1,6)$ \\
				$E_{3}$ & $(4,2,6,3)$ & $6$ & $(3,5,2)$ \\
				$E_{4}$ & $(3,5,6,4)$ & $4$ & $(6,2,3,1,6)$ \\
				$E_{5}$ & $(2,5,6,2,1)$ & $1$ & $(3,2,6,4)$ \\
				$E_{6}$ & $(1,2,5,6,2)$ & $1$ & $(3,2,6,4)$ \\
				$E_{7}$ & $(4,6,3,1,2,5)$ & $6$ & $(5,4,2)$ \\
				$E_{8}$ & $(1,2,6,3,2,1)$ & $2$ & $(1,3,5)$ \\
				$E_{9}$ & $(4,3,6,4,2,6,1)$ & $2$ & $(1,4,5)$ \\
				$E_{10}$ & $(4,6,2,6,3,1,2)$ & $1$ & $(2,3,5)$ \\
				$E_{11}$ & $(6,1,2,5,3,2,1)$ & $2$ & $(1,3,6)$ \\
				$E_{12}$ & $(4,6,3,5,4,2,5,1)$ & $2$ & $(1,4,6)$ \\
				$E_{13}$ & $(4,6,5,2,5,3,1,2)$ & $1$ & $(2,3,6)$ \\
				$E_{14}$ & $(4,6,2,5,6,1,6,3)$ & $6$ & $(3,5,2,5)$ \\
			\end{tabular}
			\caption{Words for type $F_4^{(\ast,\ast)}$. The word $d$ is applied after deleting $k$, with the original indices.}
			\label{f:tab:*E}
		\end{table}
		
		\begin{proposition}\label{f:prop:terminal}
			We have $T\subseteq S$.
		\end{proposition}
		
		\begin{proof}
			Let $\mathbf{x}=(x_1,\ldots,x_6)\in\mathbb{R}^6$. First, suppose that $x_1\ge0$ for $B=B_+$, or $x_4\ge0$ for $B=B_\ast$. Retaining the indices $2,3,4,5,6$ for $(B_+)_{\widehat{1}}$ and $1,2,3,5,6$ for $(B_\ast)_{\widehat{4}}$, we obtain
			\[
			\mu_4\mu_2\mu_5\mu_4\mu_3((B_+)_{\widehat{1}})
			=\mu_3\mu_1\mu_5\mu_2\mu_3((B_\ast)_{\widehat{4}})
			=\begin{bmatrix}
				0&-1&2&0&0\\
				1&0&0&0&0\\
				-1&0&0&1&0\\
				0&0&-1&0&1\\
				0&0&0&-1&0
			\end{bmatrix},
			\]
			which is an acyclic matrix of affine type $F_4^{(1)}$. Since $1$ is a sink of $B_+$ and $4$ is a sink of $B_\ast$, Corollary~\ref{cor:sink-region} gives $\mathbf{x}\in S$.
			
			For each row $(w,k,d)$ of Tables~\ref{f:tab:+E} and~\ref{f:tab:*E}, $k$ is a sink of $B_w$. Mutating $(B_w)_{\widehat{k}}$ along $d$, with the original vertex labels, gives an acyclic matrix of affine type. Therefore, Corollary~\ref{cor:sink-region} shows that all the regions $E_i$ and $Z_i$ lie in $S$.
			
			Finally, suppose that $h(\mathbf{x})=0$. By Lemma~\ref{lem:Kronecker}, we have $(x_5,x_6)=(-a,a)$ for some $a\in\mathbb{R}_{\ge0}$. For each $Z_i=E(w,k)$, the condition $\mathbf{x}\in Z_i$ is equivalent to $q_i\ge0$, where $q_i=(\eta_w^B(\mathbf{x}))_k$.
			
			For $B=B_+$, we may assume that $x_1=-b$ for some $b\in\mathbb{R}_{\ge0}$ by the first case of the proof. The word for $Z_1$ in Table~\ref{f:tab:+E} gives $q_1=\min\{b,x_2\}$. Thus $\mathbf{x}\in Z_1$ if $x_2\ge0$. If $x_2<0$, then we set $c=-x_2$ and $r=2x_3-b-c$. The words for $Z_2$ and $Z_3$ give
			\[
			q_2=c+[2(x_3-c)-b]_-=\min\{c,r\},\qquad
			q_3=b-[2x_3-c]_+=\min\{b,-r\},
			\]
			and hence $\mathbf{x}\in Z_2$ if $r\ge0$ and $\mathbf{x}\in Z_3$ if $r\le0$.
			
			For $B=B_\ast$, we may assume that $x_4=-b$ for some $b\in\mathbb{R}_{\ge0}$ and set $r=2x_3-b$. The words for $Z_1=E_2$ and $Z_2=E_4$ in Table~\ref{f:tab:*E} give
			\[
			q_1=b+2[x_3-b]_-=\min\{b,r\},\qquad
			q_2=b-2[x_3]_+=\min\{b,-r\},
			\]
			and hence $\mathbf{x}\in Z_1$ if $r\ge0$ and $\mathbf{x}\in Z_2$ if $r\le0$. Since each $Z_i$ is contained in $S$, this proves $h^{-1}(0)\subseteq S$.
		\end{proof}
	
	\subsection{The group $\Gamma$}
		For $B=B_+$, we set $m=2$ and consider the mutation loops
		\[
		\delta_1=P_{(2\,3)(5\,6)}\circ\eta_{(2,6,3,1,5,4,6,3,2)}^B,
		\qquad
		\delta_2=P_{(2\,3)(5\,6)}\circ\eta_{(6,3,2,6,1,4,5,2,3)}^B.
		\]
		For $B=B_\ast$, we set $m=4$ and consider the mutation loops
		\[
		\begin{aligned}
			\delta_1=P_{(4\,6\,5\,3)(2\,1)}\circ\eta_{(2,6,3,4,2,1)}^B,
			\qquad
			&\delta_2=P_{(4\,3\,6)(2\,1)}\circ\eta_{(6,3,2,1,6,4,1)}^B,\\
			\delta_3=P_{(4\,5\,3)(2\,1)}\circ\eta_{(6,2,5,3,4,2,1)}^B,
			\qquad
			&\delta_4=P_{(4\,3\,5\,6)(2\,1)}\circ\eta_{(6,5,3,2,1,5,4,1)}^B.
		\end{aligned}
		\]
		Then we define
		\[
		\Gamma=\langle\gamma,\delta_1,\ldots,\delta_m\rangle.
		\]
		Since the generators are mutation loops, every element of $\Gamma$ is a homeomorphism preserving $S$ and $\mathbb{Z}^6$.
		
		\begin{lemma}\label{f:lem:cover}
			For every $\mathbf{x}\in N\setminus T$, there is $\delta\in\Gamma$ such that
			\[
			h(\delta(\mathbf{x}))<h(\mathbf{x}).
			\]
		\end{lemma}
		
		The proof is given in Appendix~\ref{app:proofs}.
		
		\begin{proposition}\label{f:prop:density}
			The $g$-fans of types $F_4^{(\ast,+)}$ and $F_4^{(\ast,\ast)}$ are dense.
		\end{proposition}
		
		\begin{proof}
			By \eqref{eq:fan-transport} and Proposition~\ref{prop:diagonal}, it suffices to prove $S=\overline{F(B)}=\mathbb{R}^6$ for each of the two matrices above. We show that $(h,T,\Gamma)$ is a height reduction datum for $S$. Condition~(H1) follows from Proposition~\ref{f:prop:terminal} and the fact that the generators of $\Gamma$ are mutation loops. Since $h(\mathbb{Z}^6)\subseteq\mathbb{Z}_{\ge0}$ and $h^{-1}(0)\subseteq T$, (H2) holds. Condition~(H3) follows from \eqref{f:eq:normalization} and Lemma~\ref{f:lem:cover}. Since $S$ is closed and stable under nonnegative scaling, Theorem~\ref{thm:criterion} gives $S=\mathbb{R}^6$.
		\end{proof}

\section{Type \texorpdfstring{$G_2^{(\ast,\ast)}$}{G2(*,*)}}\label{sec:gstar}
	We consider the skew-symmetrizable matrix
	\[
	B=\begin{bmatrix}
		0&0&3&-3\\
		0&0&1&-1\\
		-1&-1&0&2\\
		1&1&-2&0
	\end{bmatrix}
	\]
	of type $G_2^{(\ast,\ast)}$. We construct a height reduction datum $(h,T,\Gamma)$ for $S=\overline{F(B)}$.
	
	\subsection{The function $h$ and the set $N$}
		For $\mathbf{x}=(x_1,x_2,x_3,x_4)\in\mathbb{R}^4$, we define
		\[
		h(\mathbf{x})=\mathfrak{m}(x_3,x_4),
		\qquad
		N=\left\{\mathbf{x}\in\mathbb{R}^4\;\middle|\;
		\begin{array}{l}
			x_3\le0,\ x_4\le0,\\
			x_2\ge-(x_3+x_4)/2,\\
			x_1\ge-3(x_3+x_4)/2
		\end{array}\right\}.
		\]
		We consider the mutation loops
		\[
		\gamma=P_{(3\,4)}\circ\eta_3^B,
		\qquad
		\tau_1=P_{(3\,4\,2)}\circ\eta_{(2,4,3)}^B,
		\qquad
		\tau_2=\eta_{(1,4,3,1,4,1,3)}^B.
		\]
		In particular,
		\begin{equation}\label{gs:eq:gamma}
			\gamma(\mathbf{x}) =\bigl(x_1+3[x_3]_+,x_2+[x_3]_+,x_4+2[x_3]_-,-x_3\bigr).
		\end{equation}
		
		\begin{lemma}\label{gs:lem:normalize}
			If $h(\mathbf{x})>0$, then there is a finite composition $\zeta$ of $\gamma^{\pm1},\tau_1,\tau_2$ such that
			\begin{equation}\label{gs:eq:normalization}
				\zeta(\mathbf{x})\in N,
				\qquad h(\zeta(\mathbf{x}))=h(\mathbf{x}).
			\end{equation}
		\end{lemma}
		
		\begin{proof}
			By \eqref{eq:normalization}, replacing $\mathbf{x}$ by $\gamma^{k(x_3,x_4)}(\mathbf{x})$ if necessary, we may assume that $\mathbf{x}$ has the form $(x_1,x_2,-a,-b)$ for some $a,b\in\mathbb{R}_{\ge0}$ with $H=a+b=h(\mathbf{x})>0$.
			
			For $i=1,2$, we set $\mathbf{z}_i=\tau_i(\mathbf{x})$. Computing these maps, we obtain $h(\mathbf{z}_i)=H$ and the following:
			\[
			\begin{array}{c|c|c}
				i&2(\mathbf{z}_i)_2+(\mathbf{z}_i)_3+(\mathbf{z}_i)_4
				&2(\mathbf{z}_i)_1+3(\mathbf{z}_i)_3+3(\mathbf{z}_i)_4\\\hline
				1&H-2x_2&2x_1-3H\\
				2&2x_2-H&3H-2x_1
			\end{array}
			\]
			Since $h(\mathbf{z}_i)=H>0$, \eqref{eq:normalization} gives $k_i=k((\mathbf{z}_i)_3,(\mathbf{z}_i)_4)\in\mathbb{Z}$ such that
			\[
			\mathbf{y}_i=\gamma^{k_i}(\mathbf{z}_i)
			\]
			satisfies $(\mathbf{y}_i)_3,(\mathbf{y}_i)_4\le0$ and $h(\mathbf{y}_i)=-(\mathbf{y}_i)_3-(\mathbf{y}_i)_4=H$. Since \eqref{gs:eq:gamma} shows that $\gamma$ preserves
			\[
			2x_2+x_3+x_4,
			\qquad
			2x_1+3x_3+3x_4,
			\]
			we have
			\[
			2(\mathbf{y}_i)_2-H=2(\mathbf{z}_i)_2+(\mathbf{z}_i)_3+(\mathbf{z}_i)_4,
			\qquad
			2(\mathbf{y}_i)_1-3H=2(\mathbf{z}_i)_1+3(\mathbf{z}_i)_3+3(\mathbf{z}_i)_4.
			\]
			Then the table above gives
			\[
			\bigl((\mathbf{y}_1)_1,(\mathbf{y}_1)_2\bigr)=(x_1,H-x_2),
			\qquad
			\bigl((\mathbf{y}_2)_1,(\mathbf{y}_2)_2\bigr)=(3H-x_1,x_2).
			\]
			If $x_2<H/2$, then we apply $\tau_1$ and normalize the last two coordinates by a power of $\gamma$ as above. This replaces $x_2$ by $H-x_2$ and fixes $x_1$. If $x_1<3H/2$, then we apply $\tau_2$ to the resulting vector and normalize again. This replaces $x_1$ by $3H-x_1$ and fixes the second coordinate. Both operations preserve $H$, and hence the final vector satisfies \eqref{gs:eq:normalization}.
		\end{proof}
	
	\subsection{The set $T$}
		We define
		\[
		\begin{aligned}
		T=h^{-1}(0)&\cup\{\mathbf{x}\in N\mid x_2\ge h(\mathbf{x})\}\\
		&\cup\{\mathbf{x}\in N\mid x_1\ge3h(\mathbf{x})\}\\
		&\cup\{\mathbf{x}\in N\mid x_1+x_2\ge3h(\mathbf{x})-x_4\}.
		\end{aligned}
		\]
		
		\begin{proposition}\label{gs:prop:terminal}
			We have $T\subseteq S$.
		\end{proposition}
		
		\begin{proof}
			Let $\mathbf{x}=(x_1,x_2,x_3,x_4)\in\mathbb{R}^4$. First, suppose that $h(\mathbf{x})=0$. By Lemma~\ref{lem:Kronecker}, we have $\mathbf{x}=(x_1,x_2,-a,a)$ for some $a\in\mathbb{R}_{\ge0}$. If $x_1,x_2\ge0$, then for each $n\in\mathbb{Z}_{\ge1}$, we have $(x_1,x_2,a/n,0)\in\mathbb{R}_{\ge0}^4\subseteq F(B)$, and \eqref{gs:eq:gamma} gives
			\[
			\gamma^n\left(x_1,x_2,\frac{a}{n},0\right)=
			\left(x_1+\frac{3a}{n},x_2+\frac{a}{n},\frac{a(1-n)}{n},\frac{a(n-2)}{n}\right)
			\in F(B).
			\]
			Therefore, taking $n\to\infty$ gives $\mathbf{x}\in S$. On the other hand, computing $\tau_1$ and $\tau_2$, we obtain
			\[
			\tau_1(x_1,x_2,-a,a)=(x_1,-x_2,-a,a),
			\qquad
			\tau_2(x_1,x_2,-a,a)=(-x_1,x_2,-a,a).
			\]
			Thus, by applying $\tau_1$ and $\tau_2$ as needed, we can send $\mathbf{x}$ to
			\[
			(|x_1|,|x_2|,-a,a)\in S.
			\]
			Since $\tau_1$ and $\tau_2$ are homeomorphisms preserving $S$, we have $\mathbf{x}\in S$. This proves $h^{-1}(0)\subseteq S$.
			
			It remains to consider $\mathbf{x}\in T$ with $h(\mathbf{x})>0$. Since $\mathbf{x}\in N$, it has the form $(x_1,x_2,-a,-b)$ for some $a,b\in\mathbb{R}_{\ge0}$ with
			\[
			x_2\ge H/2,
			\qquad x_1\ge3H/2,
			\]
			where $H=a+b$. We use the cluster cones in Table~\ref{gs:tab:cones} to show that $\mathbf{x}\in S$. By \eqref{eq:cone-membership}, $\mathbf{x}$ lies in the cluster cone reached by a word $w$ if and only if
			\[
			C_w^{\mathsf T}D\mathbf{x}\ge0,
			\]
			where $D=\operatorname{diag}(1,3,3,3)$. Computing $C_w$ by \eqref{eq:c-mutation} and using $a,b\ge0$, we obtain the conditions in the corresponding row of Table~\ref{gs:tab:cones}.
			
			\begin{table}[htbp]
				\renewcommand{\arraystretch}{1.1}
				\begin{tabular}{c|l|l}
					No. & $w$ & Conditions, in addition to $a,b\ge0$ \\
					\hline\hline
					1 & $(4,1,4,3)$ & $x_2\ge H,\quad 3b/2\le x_1\le2b$ \\
					2 & $(4,1,3,4)$ & $x_2\ge H,\quad 2b\le x_1\le\min\{a+2b,3b\}$ \\
					3 & $(4,1,3)$ & $x_2\ge H,\quad a+2b\le x_1\le3b$ \\
					4 & $(4,1,3,1)$ & $x_2\ge H,\quad \max\{a+2b,3b\}\le x_1\le a+3b$ \\
					5 & $(4,3,1,3,1)$ & $x_2\ge H,\quad a+3b\le x_1\le3a/2+3b$ \\
					6 & $(4,3,1,3)$ & $x_2\ge H,\quad 3a/2+3b\le x_1\le2a+3b$ \\
					7 & $(4,3,1)$ & $x_2\ge H,\quad 2a+3b\le x_1\le3H$ \\
					8 & $(4,3)$ & $x_2\ge H,\quad x_1\ge3H$ \\
					9 & $(4,2,3)$ & $0\le x_2\le b,\quad x_1\ge3H$ \\
					10 & $(4,3,2)$ & $b\le x_2\le H,\quad x_1\ge3H$ \\
					11 & $(4,3,2,1)$ & $x_2\le H,\quad x_1\le3H,\quad x_1+x_2\ge3H+b$ \\
				\end{tabular}
				\caption{Cluster cones for type $G_2^{(\ast,\ast)}$, with $\mathbf{x}=(x_1,x_2,-a,-b)$ and $H=a+b$.}
				\label{gs:tab:cones}
			\end{table}
			
			First, suppose that $x_2\ge H$. If $a\le b$, then rows 1--8 cover the range $x_1\ge 3b/2$, whereas if $a>b$, then rows 4--8 cover the range $x_1\ge a+2b$. In either case, the range $x_1\ge 3H/2$ is covered. Therefore, $\mathbf{x}\in F(B)$.
			
			Next, suppose that $x_1\ge3H$. Since rows~8--10 cover the range $x_2\ge 0$, $\mathbf{x}\in F(B)$.
			
			Finally, suppose that $x_1+x_2\ge3H+b$. We may assume that $x_2<H$ and $x_1<3H$ since otherwise the above applies. Then row~11 gives $\mathbf{x}\in F(B)$. This proves $T\setminus h^{-1}(0)\subseteq S$.
		\end{proof}
	
	\subsection{The group $\Gamma$}
		For the mutation loops
		\[
		\delta_1=P_{(3\,2)}\circ\eta_{(2,4,1)}^B,
		\qquad
		\delta_2=\eta_{(4,2,1)}^B,
		\]
		we define
		\[
		\Gamma=\langle\gamma,\tau_1,\tau_2,\delta_1,\delta_2\rangle.
		\]
		Since the generators are mutation loops, every element of $\Gamma$ is a homeomorphism preserving $S$ and $\mathbb{Z}^4$.
		
		\begin{lemma}\label{gs:lem:cover}
			For every $\mathbf{x}\in N\setminus T$, there is $\delta\in\Gamma$ such that
			\[
			h(\delta(\mathbf{x}))<h(\mathbf{x}).
			\]
		\end{lemma}
		
		The proof is given in Appendix~\ref{app:proofs}.
		
		\begin{proposition}\label{gs:prop:density}
			The $g$-fan of type $G_2^{(\ast,\ast)}$ is dense.
		\end{proposition}
		
		\begin{proof}
			By \eqref{eq:fan-transport} and Proposition~\ref{prop:diagonal}, it suffices to prove $S=\overline{F(B)}=\mathbb{R}^4$. We show that $(h,T,\Gamma)$ is a height reduction datum for $S$. Condition~(H1) follows from Proposition~\ref{gs:prop:terminal} and the fact that the generators of $\Gamma$ are mutation loops. Since $h(\mathbb{Z}^4)\subseteq\mathbb{Z}_{\ge0}$ and $h^{-1}(0)\subseteq T$, (H2) holds. Condition~(H3) follows from Lemmas~\ref{gs:lem:normalize} and~\ref{gs:lem:cover}. Since $S$ is closed and stable under nonnegative scaling, Theorem~\ref{thm:criterion} gives $S=\mathbb{R}^4$.
		\end{proof}

\section{Types \texorpdfstring{$X_7$}{X7} and \texorpdfstring{$X_6$}{X6}}\label{sec:x7}
	We consider the skew-symmetric matrix
	\[
	B=\begin{bmatrix}
		0&1&-1&1&-1&1&-1\\
		-1&0&2&0&0&0&0\\
		1&-2&0&0&0&0&0\\
		-1&0&0&0&2&0&0\\
		1&0&0&-2&0&0&0\\
		-1&0&0&0&0&0&2\\
		1&0&0&0&0&-2&0
	\end{bmatrix}
	\]
	of type $X_7$. For $\mathbf{x}=(x_1,\ldots,x_7)\in\mathbb{R}^7$, we define
	\[
	\lambda(\mathbf{x})=2x_1+\sum_{i=2}^7 x_i.
	\]
	We first determine $\overline{F(B)}$ and then use the projection onto the first six coordinates to deduce density in type $X_6$. To prove that $\overline{F(B)}=\{\mathbf{x}\in\mathbb{R}^7\mid\lambda(\mathbf{x})\ge0\}$, we set
	\begin{equation}\label{x7:eq:S}
		S=\overline{F(B)}\cup
		\{\mathbf{x}\in\mathbb{R}^7\mid\lambda(\mathbf{x})\le0\}
	\end{equation}
	and construct a height reduction datum $(h,T,\Gamma)$ for $S$.
	
	\subsection{The function $h$ and the set $N$}
		We define
		\[
		h(\mathbf{x})=\sum_{i=1}^3\mathfrak{m}(x_{2i},x_{2i+1}).
		\]
		We call $(x_2,x_3)$, $(x_4,x_5)$ and $(x_6,x_7)$ the three \emph{arms} of $\mathbf{x}$. We say that
		\begin{itemize}
			\item an arm is \emph{normal} if it is nonnegative or has the form $(-a,a)$ for some $a\in\mathbb{R}_{\ge0}$;
			\item a vector is \emph{arm-normal} if all three arms are normal.
		\end{itemize}
		Since a normal arm has positive coordinate sum precisely when it is nonzero and nonnegative, we can arrange that all such arms come first by imposing the following condition:
		\begin{equation}\label{x7:eq:arm-order}
			x_{2i}+x_{2i+1}>0
			\quad\Longrightarrow\quad
			x_{2j}+x_{2j+1}>0
			\qquad (1\le j<i\le3).
		\end{equation}
		We define
		\[
		N=\{\mathbf{x}\in\mathbb{R}^7\mid
		\text{$\mathbf{x}$ is arm-normal and satisfies \eqref{x7:eq:arm-order}, $\lambda(\mathbf{x})>0$}\}.
		\]
		
		For $i\in\{1,2,3\}$, we consider the mutation loop
		\[
		\gamma_i=P_{(2i\,\,2i+1)}\circ\eta_{2i}^B.
		\]
		It acts on the first coordinate and the arm $(x_{2i},x_{2i+1})$ by
		\begin{equation}\label{x7:eq:alpha}
			(x_1,x_{2i},x_{2i+1})
			\longmapsto
			\bigl(x_1+[x_{2i}]_+,\ x_{2i+1}+2[x_{2i}]_-,\ -x_{2i}\bigr),
		\end{equation}
		and fixes the other arms. Thus these maps commute. We also use the arm permutations
		\[
		\sigma_1=P_{(2\,4)(3\,5)},\qquad
		\sigma_2=P_{(4\,6)(5\,7)},
		\]
		which leave $B$ unchanged. By \eqref{x7:eq:alpha} and Lemma~\ref{lem:Kronecker}, we have
		\[
		h(\mathbf{x})=h(\gamma_i(\mathbf{x}))=h(\sigma_j(\mathbf{x})),
		\qquad
		\lambda(\mathbf{x})=\lambda(\gamma_i(\mathbf{x}))=\lambda(\sigma_j(\mathbf{x}))
		\]
		for $i\in\{1,2,3\}$ and $j\in\{1,2\}$. Moreover, $\gamma_i$ and $\sigma_j$ preserve $S$ and $\mathbb{Z}^7$.
		
		By \eqref{x7:eq:alpha}, $\gamma_i$ acts on the $i$th arm by $\varphi$ and fixes the other two arms. If $\mathfrak{m}(x_{2i},x_{2i+1})>0$, then we take $k=k(x_{2i},x_{2i+1})$ as in \eqref{eq:normalization}. Thus $\varphi^k(x_{2i},x_{2i+1})=(-a,-b)$ for some $a,b\in\mathbb{R}_{\ge0}$. Since $\varphi^{-2}(-a,-b)=(a,b)$, the map $\gamma_i^{k-2}$ makes this arm nonnegative. Since an arm on which $\mathfrak{m}$ vanishes is already normal by Lemma~\ref{lem:Kronecker}, this normalizes all three arms. Then we use $\sigma_1$ and $\sigma_2$ to arrange the arms so that \eqref{x7:eq:arm-order} holds. Therefore, for every $\mathbf{x}$ with $\lambda(\mathbf{x})>0$, there is a finite composition $\zeta$ of $\gamma_1^{\pm1}$, $\gamma_2^{\pm1}$, $\gamma_3^{\pm1}$, $\sigma_1$ and $\sigma_2$ such that
		\begin{equation}\label{x7:eq:normalization}
			\zeta(\mathbf{x})\in N,\qquad
			h(\zeta(\mathbf{x}))=h(\mathbf{x}),\qquad
			\lambda(\zeta(\mathbf{x}))=\lambda(\mathbf{x}).
		\end{equation}
		
		\begin{lemma}\label{x7:lem:terminal}
			Every arm-normal vector $\mathbf{x}$ with $x_1\ge0$ belongs to $\overline{F(B)}$.
		\end{lemma}
		
		\begin{proof}
			We argue by induction on the number of arms of the form $(-a,a)$ with $a>0$. If all arms are nonnegative, then $\mathbf{x}\in\mathbb{R}_{\ge0}^7\subseteq F(B)$. Otherwise, after permuting the arms, we may assume that $(x_2,x_3)=(-a,a)$ for some $a\in\mathbb{R}_{>0}$. For each $n\in\mathbb{Z}_{\ge1}$, the induction hypothesis gives
			\[
			(x_1,0,a/n,x_4,x_5,x_6,x_7)\in\overline{F(B)}.
			\]
			Since $\gamma_1$ preserves $\overline{F(B)}$, \eqref{x7:eq:alpha} gives
			\[
			\gamma_1^{-n}(x_1,0,a/n,x_4,x_5,x_6,x_7)
			=(x_1,-a,a+a/n,x_4,x_5,x_6,x_7)\in\overline{F(B)}.
			\]
			Therefore, taking $n\to\infty$ gives $\mathbf{x}\in\overline{F(B)}$.
		\end{proof}
	
	\subsection{The set $T$}\label{x7:sec:regions}
		For the words $w_i$ in Table~\ref{x7:tab:terminal}, we define
		\[
		E_i=\{\mathbf{x}\in\mathbb{R}^7\mid
		\eta_{w_i}^B(\mathbf{x})\in\mathbb{R}_{\ge0}^7\},
		\]
		and
		\[
		\begin{aligned}
			T={}&\{\mathbf{x}\in\mathbb{R}^7\mid\lambda(\mathbf{x})\le0\}
			\cup\{\mathbf{x}\in\mathbb{R}^7\mid\lambda(\mathbf{x})\ge h(\mathbf{x})\}\\
			&\cup\{(-c,2c,x_3,-a,a,-b,b)\in\mathbb{R}^7\mid a,b,c,x_3\ge0\}
			\cup\bigcup_{i=1}^{11}E_i.
		\end{aligned}
		\]
		
		\begin{table}[htbp]	
			\renewcommand{\arraystretch}{1.1}
			\begin{tabular}{c|lc@{\qquad}c|l}
				$i$ & $w_i$ && $i$ & $w_i$\\
				\cline{1-2}\cline{4-5}
				1 & $(1)$       && 7  & $(1,4,6)$\\
				2 & $(1,2)$     && 8  & $(4,1,2,4)$\\
				3 & $(1,4)$     && 9  & $(6,1,2,6)$\\
				4 & $(1,6)$     && 10 & $(6,1,4,6)$\\
				5 & $(1,2,4)$   && 11 & $(6,4,1,2)$\\
				6 & $(1,2,6)$   \\
			\end{tabular}\vspace{1mm}
			\caption{Words defining the sets $E_i$ for type $X_7$.}
			\label{x7:tab:terminal}
		\end{table}
		
		We also use the mutation loop
		\[
		\tau=P_{(1\,6\,7)(4\,5)}\circ \eta_{(1,6,7,5,4,7,1,6,2)}^B.
		\]
		
		\begin{proposition}\label{x7:prop:terminal}
			We have $T\subseteq S$.
		\end{proposition}
		
		\begin{proof}
			Let $\mathbf{x}=(x_1,\ldots,x_7)\in\mathbb{R}^7$. If $\lambda(\mathbf{x})\le0$, then $\mathbf{x}\in S$ by definition. Suppose that $\lambda(\mathbf{x})>0$ and $\lambda(\mathbf{x})\ge h(\mathbf{x})$. By \eqref{x7:eq:normalization}, we may replace $\mathbf{x}$ by $\zeta(\mathbf{x})$ and assume that $\mathbf{x}\in N$, since $\zeta$ preserves $S$, $h$ and $\lambda$. Since $\mathbf{x}$ is arm-normal, we have
			\[
			h(\mathbf{x})=\sum_{i=2}^7x_i,
			\qquad
			2x_1=\lambda(\mathbf{x})-h(\mathbf{x})\ge0.
			\]
			Therefore, Lemma~\ref{x7:lem:terminal} gives $\mathbf{x}\in\overline{F(B)}\subseteq S$.
			
			Next, suppose that $\mathbf{x}=(-c,2c,x_3,-a,a,-b,b)$ with $a,b,c,x_3\in\mathbb{R}_{\ge0}$. If $c=0$, then Lemma~\ref{x7:lem:terminal} applies. Suppose that $c>0$. For $\varepsilon\in\mathbb{R}_{\ge0}$ with $\varepsilon\le c$, computing $\tau$ gives
			\begin{equation}\label{x7:eq:tau}
				\tau(-c,2c+\varepsilon,x_3,-a,a,-b,b)
				=(-c+\varepsilon,2c-\varepsilon,x_3,-a,a,-b,b).
			\end{equation}
			For each $n\in\mathbb{Z}_{\ge1}$, let $\varepsilon=c/n$ and define
			\[
			\mathbf{v}_j=(-j\varepsilon,(2j+1)\varepsilon,x_3,-a,a,-b,b)
			\qquad(0\le j\le n).
			\]
			Lemma~\ref{x7:lem:terminal} gives $\mathbf{v}_0\in\overline{F(B)}$. For $1\le j\le n$, applying \eqref{x7:eq:tau} with $j\varepsilon$ in place of $c$ gives $\tau(\mathbf{v}_j)=\mathbf{v}_{j-1}$. Since $\tau$ preserves $\overline{F(B)}$, we obtain
			\[
			(-c,2c+c/n,x_3,-a,a,-b,b)=\mathbf{v}_n=\tau^{-n}(\mathbf{v}_0)\in\overline{F(B)}.
			\]
			Therefore, taking $n\to\infty$ gives $\mathbf{x}\in\overline{F(B)}\subseteq S$.
			
			Finally, for each $i$, the nonnegative orthant is contained in $F(B_{w_i})$, and hence \eqref{eq:fan-transport} gives $E_i\subseteq F(B)\subseteq S$. This proves $T\subseteq S$.
		\end{proof}
	
	\subsection{The group $\Gamma$}\label{x7:sec:descent}
		For the words $v_i$ and permutations $\rho_i$ in Table~\ref{x7:tab:loops}, we define the mutation loops
		\[
		\delta_i=P_{\rho_i}\circ\eta_{v_i}^B\qquad(1\le i\le15)
		\]
		and
		\[
		\Gamma=\langle\gamma_1,\gamma_2,\gamma_3,\sigma_1,\sigma_2,
		\delta_1,\ldots,\delta_{15}\rangle.
		\]
		All generators preserve $F(B)$, its closure and $\mathbb{Z}^7$. Since computing $\delta_i$ gives
		\[
		\lambda(\delta_i(\mathbf{x}))=\lambda(\mathbf{x}) \quad(1\le i\le15)
		\]
		and the other generators also preserve $\lambda$, every element of $\Gamma$ preserves $S$ and $\mathbb{Z}^7$.
		
		\begin{table}[htbp]
			\renewcommand{\arraystretch}{1.1}
			\begin{tabular}{c|l|l}
				$i$ & $v_i$ & $\rho_i$\\
				\hline\hline
				1 & $(1,3,2)$ & $(1\,2\,3)(4\,7\,6\,5)$\\
				2 & $(1,5,4)$ & $(1\,4\,7\,6\,3)(2\,5)$\\
				3 & $(1,7,6)$ & $(1\,6\,3)(2\,7\,4\,5)$\\
				4 & $(2,1,5,4)$ & $(1\,4\,7\,6\,2\,5\,3)$\\
				5 & $(2,1,7,6)$ & $(1\,6\,2\,7\,4\,5\,3)$\\
				6 & $(4,1,3,2)$ & $(1\,2\,3)(4\,7\,6)$\\
				7 & $(4,1,7,6)$ & $(1\,6\,3)(2\,7\,5)$\\
				8 & $(6,1,3,2)$ & $(1\,2\,3)(4\,6\,5)$\\
				9 & $(6,1,5,4)$ & $(1\,4\,6\,3)(2\,5)$\\
				10 & $(4,2,1,7,6)$ & $(1\,6\,2\,7\,5\,3)$\\
				11 & $(6,1,4,6,2)$ & $(1\,2\,7\,6\,5\,3)$\\
				12 & $(6,2,1,5,4)$ & $(1\,4\,6\,2\,5\,3)$\\
				13 & $(6,4,1,3,2)$ & $(1\,2\,3)(4\,6)$\\
				14 & $(1,7,4,6,5,1,7,4)$ & $(1\,4)(2\,3)$\\
				15 & $(2,1,7,5,6,4,7,1,5)$ & $(1\,5\,7\,6)$\\
			\end{tabular}\vspace{1mm}
			\caption{Mutation loops for type $X_7$.}
			\label{x7:tab:loops}
		\end{table}
		
		\begin{lemma}\label{x7:lem:cover}
			For every $\mathbf{x}\in N\setminus T$, there is $\delta\in\Gamma$ such that
			\[
			h(\delta(\mathbf{x}))<h(\mathbf{x}).
			\]
		\end{lemma}
		
		The proof is given in Appendix~\ref{app:proofs}.
	
	\subsection{The $g$-fans of types $X_7$ and $X_6$}
		Up to relabeling, the mutation class of $B$ consists of $B$ and $B'=\mu_1(B)$ \cite[Figure~1]{S14}.
		
		\begin{proposition}\label{x7:thm:halfspace}
			We have
			\[
			\overline{F(B)}=\{\mathbf{x}\in\mathbb{R}^7\mid\lambda(\mathbf{x})\ge0\},\qquad
			\overline{F(B')}=\Bigl\{\mathbf{y}\in\mathbb{R}^7\Bigm|\sum_{i=1}^7 y_i\ge0\Bigr\}.
			\]
		\end{proposition}
		
		\begin{proof}
			We first show that $(h,T,\Gamma)$ is a height reduction datum for $S$. Condition (H1) follows from Proposition~\ref{x7:prop:terminal} and the properties of the generators of $\Gamma$. Since $h(\mathbb{Z}^7)\subseteq\mathbb{Z}$ and $h(\mathbf{x})>\lambda(\mathbf{x})>0$ for $\mathbf{x}\in\mathbb{R}^7\setminus T$, (H2) holds. Condition~(H3) follows from \eqref{x7:eq:normalization} and Lemma~\ref{x7:lem:cover}. Since $S$ is closed and stable under nonnegative scaling, Theorem~\ref{thm:criterion} gives $S=\mathbb{R}^7$. By \eqref{x7:eq:S} and closedness, we obtain
			\[
			\{\mathbf{x}\in\mathbb{R}^7\mid\lambda(\mathbf{x})\ge0\}\subseteq\overline{F(B)}.
			\]
			
			For the reverse inclusion, we set $\mathbf{u}=(2,1,1,1,1,1,1)$. By \cite[Proposition~2]{S14}, all entries of $C_t^{-1}\mathbf{u}$ are positive. Since $B$ is skew-symmetric, tropical duality gives $G_t^{\mathsf T}=C_t^{-1}$, and
			\[
			\lambda(\mathbf{g}_{j;t})=(G_t^{\mathsf T}\mathbf{u})_j=(C_t^{-1}\mathbf{u})_j>0
			\qquad(1\le j\le7).
			\]
			Thus every cluster cone is contained in the closed half-space $\{\lambda\ge0\}$, and hence so is $\overline{F(B)}$.
			
			Finally, the formula for $\overline{F(B')}$ follows from \eqref{eq:fan-transport} and the identity
			\[
			\sum_{i=1}^7\bigl(\eta_1^B(\mathbf{x})\bigr)_i=2x_1+\sum_{i=2}^7 x_i=\lambda(\mathbf{x}).
			\qedhere
			\]
		\end{proof}
		
		\begin{corollary}\label{x:prop:density}
			The $g$-fan of type $X_6$ is dense.
		\end{corollary}
		
		\begin{proof}
			Let $\pi:\mathbb{R}^7\to\mathbb{R}^6$ be the projection onto the first six coordinates. Deleting vertex $7$ from the quiver of $B$ gives the quiver of type $X_6$ in Figure~\ref{fig:exceptional diagrams}. By Proposition~\ref{prop:projection}, we have $\pi(F(B))\subseteq F(B_{\widehat{7}})$.
			
			Since the coefficient of $x_7$ in $\lambda(\mathbf{x})$ is positive, the half-space $\{\lambda\ge0\}$ projects onto $\mathbb{R}^6$. Thus Proposition~\ref{x7:thm:halfspace} and continuity of $\pi$ give
			\[
			\mathbb{R}^6=\pi\bigl(\overline{F(B)}\bigr)
			\subseteq\overline{\pi(F(B))}
			\subseteq\overline{F(B_{\widehat{7}})}.
			\]
			Since density is invariant under mutation and relabeling, the assertion follows.
		\end{proof}

\section{Proofs of the classification theorems}\label{sec:classification-proofs}
	In this section, we prove Theorems~\ref{thm:cluster-classification} and~\ref{thm:jacobian-classification}.
	
	\begin{proof}[Proof of Theorem~\ref{thm:cluster-classification}]
		By Proposition~\ref{prop:known-cluster-density}(1), it suffices to consider mutation-finite matrices. By Theorem~\ref{thm:classify mutation-finite} and Proposition~\ref{prop:known-cluster-density}(2)--(4), the assertion is already known except for the types
		\[
		G_2^{(\ast,+)},\quad F_4^{(\ast,+)},\quad F_4^{(\ast,\ast)},\quad
		G_2^{(\ast,\ast)},\quad X_6,\quad X_7.
		\]
		Density for the first five types follows from Propositions~\ref{gp:prop:density}, \ref{f:prop:density} and~\ref{gs:prop:density} together with Corollary~\ref{x:prop:density}, while non-density in type $X_7$ follows from Proposition~\ref{x7:thm:halfspace}.
	\end{proof}
	
	\begin{proof}[Proof of Theorem~\ref{thm:jacobian-classification}]
		By Proposition~\ref{prop:known-jacobian-density}, it remains to prove that $J(Q,W)$ is $g$-tame when $Q$ has type $X_6$ or $X_7$. Let $B$ be the exchange matrix of $Q$. For type $X_6$, $\mathcal{F}(B)$ is dense by Theorem~\ref{thm:cluster-classification}, and $J(Q,W)$ is $g$-tame by Proposition~\ref{prop:cluster-jacobian}.
		
		For type $X_7$, Proposition~\ref{prop:cluster-jacobian} and Lemma~\ref{lem:two-fans-mutation} reduce the assertion to showing that $F(B)\cup\bigl(-F(-B)\bigr)$ is dense in $\mathbb{R}^7$ for the matrix $B$ in Section~\ref{sec:x7}. For the permutation matrix
		\[
		P=P_{(2\,3)(4\,5)(6\,7)},
		\]
		we have
		\[
		PBP^{-1}=-B,\qquad \lambda(P\mathbf{x})=\lambda(\mathbf{x}),
		\]
		where $\lambda(\mathbf{x})=2x_1+\sum_{i=2}^7x_i$. By Proposition~\ref{x7:thm:halfspace} and relabeling, we obtain
		\[
		\overline{F(-B)}=P\overline{F(B)}
		=\overline{F(B)}
		=\{\mathbf{x}\in\mathbb{R}^7\mid\lambda(\mathbf{x})\ge0\}.
		\]
		Therefore,
		\[
		\begin{aligned}
			\overline{F(B)\cup\bigl(-F(-B)\bigr)}
			&=\overline{F(B)}\cup\bigl(-\overline{F(-B)}\bigr)\\
			&=\{\mathbf{x}\in\mathbb{R}^7\mid\lambda(\mathbf{x})\ge0\}
			\cup\{\mathbf{x}\in\mathbb{R}^7\mid\lambda(\mathbf{x})\le0\}\\
			&=\mathbb{R}^7,
		\end{aligned}
		\]
		as required.
	\end{proof}

\section{Applications}\label{sec:gfan-applications}

	\subsection{Atomicity of the theta basis}
		We refer to \cite{BFZ05,FZ07} for upper cluster algebras and principal coefficients, and to \cite{GHKK18} for theta functions. Let $\mathcal{U}_{\mathrm{prin}}(B)$ be the classical upper cluster algebra over $\mathbb{Z}$ with principal coefficients and invertible frozen variables. An element of $\mathcal{U}_{\mathrm{prin}}(B)$ is called \emph{universally positive} if its Laurent expansion in every cluster has nonnegative integer coefficients, with the frozen variables included in the Laurent monomials. A $\mathbb{Z}$-basis is called \emph{atomic} if its nonnegative integer span is the set of universally positive elements (cf.~\cite{SZ04}).
		
		\begin{corollary}\label{cor:gfan-atomicity}
			Let $B$ be a connected mutation-finite skew-symmetrizable matrix outside the three classes listed in Theorem~\ref{thm:cluster-classification}. Then the theta functions, including all their frozen Laurent monomial multiples, form an atomic basis of $\mathcal{U}_{\mathrm{prin}}(B)$.
		\end{corollary}
		
		\begin{proof}
			The cluster complex for principal coefficients has maximal cones $\mathcal{C}_t(B)\times\mathbb{R}^n$ for $t\in\mathbb{T}_n$ (see \cite[proof of Proposition~5.22]{MQ23}). By Theorem~\ref{thm:cluster-classification}, its support $F(B)\times\mathbb{R}^n$ is dense and hence is not contained in any closed half-space. Thus, by \cite[Definition~0.6 and Proposition~0.14]{GHKK18}, the full Fock-Goncharov conjecture holds for the cluster variety with principal coefficients, and hence the theta functions form a basis of the upper cluster algebra defined over $\mathbb{Q}$.
			
			For $f\in\mathcal{U}_{\mathrm{prin}}(B)$, we write
			\[
			f=\sum_{\mathbf{p}\in E}a_{\mathbf{p}}\vartheta_{\mathbf{p}},
			\]
			where $a_{\mathbf{p}}\in\mathbb{Q}$ and $E$ is a finite subset of the exponent lattice $\mathbb{Z}^{2n}$ of the initial seed with principal coefficients. Following the argument in the proof of \cite[Theorem~1]{M17}, we show that each $a_{\mathbf{p}}$ occurs as a Laurent coefficient of $f$ in some cluster.
			
			Fix $\mathbf{m}\in E$. By density, we may choose $t$ and a generic point $\mathbf{q}$ in the interior of $\mathcal{C}_t(B)\times\mathbb{R}^n$ sufficiently close to $\mathbf{m}$. Since $E$ is finite, \cite[Lemma~5.20]{MQ23} gives a Laurent monomial whose coefficient in the expansion of $\vartheta_{\mathbf{p}}$ at $\mathbf{q}$ is $1$ if $\mathbf{p}=\mathbf{m}$ and $0$ for all $\mathbf{p}\in E\setminus\{\mathbf{m}\}$. Thus the coefficient of this monomial in the expansion of $f$ at $\mathbf{q}$ is $a_{\mathbf{m}}$. On the other hand, by \cite[Proposition~5.14]{MQ23}, this expansion agrees with the Laurent expansion of $f$ in the cluster chart at $t$. It follows that each $a_{\mathbf{m}}$ is an integer. Since the theta functions are universally positive by \cite[Theorem~0.3(6)]{GHKK18}, they belong to $\mathcal{U}_{\mathrm{prin}}(B)$ and hence form a $\mathbb{Z}$-basis of this algebra.
			
			If $f$ is universally positive, then each $a_{\mathbf{m}}$ is nonnegative since it occurs as a Laurent coefficient of $f$ in some cluster. Conversely, any nonnegative integer linear combination of theta functions is universally positive. Thus this basis is atomic.
		\end{proof}

	\subsection{Two-term silting mutation graphs}\label{sec:mutation graph}
		We refer to \cite{AI12,AIR14} for the theory of silting mutation. For a finite-dimensional algebra $A$, let $\mathcal{G}(A)$ be the graph whose vertices are the isomorphism classes of basic two-term silting complexes in $K^b(\proj A)$ and whose edges are pairs of vertices related by mutation at one indecomposable direct summand.
		
		\begin{corollary}\label{cor:gfan-silting-components}
			Let $K$, $Q$ and $W$ be as in Theorem~\ref{thm:jacobian-classification}, and set $A=J(Q,W)$. Suppose that $Q$ is mutation-finite. If $Q$ is of type $X_7$ or arises from a triangulation of a closed surface with exactly one puncture, then $\mathcal{G}(A)$ has exactly two connected components, containing $A$ and $A[1]$, respectively. In all other cases, $\mathcal{G}(A)$ is connected.
		\end{corollary}
		
		\begin{proof}
			By the scalar extension argument in Section~\ref{sec:jacobian-prelim}, we may assume that $K$ is algebraically closed. It then suffices to consider types $X_6$ and $X_7$ by \cite[Proposition~5.10]{PY23} (see also \cite[Corollary~1.4]{Y20} for the surface case). Let $B$ be the exchange matrix of $Q$. By \cite[Theorem~5.5]{PY23}, with the conventions of Section~\ref{sec:jacobian-prelim}, the unions of the $g$-vector cones in the components containing $A$ and $A[1]$ are $F(B)$ and $-F(-B)$, respectively. The $g$-vector cone of each vertex has nonempty interior disjoint from the cones of all other vertices \cite[Corollary~6.7]{DIJ19}. Thus, if the union of the cones in a collection of components is dense, then there can be no other components.
			
			In type $X_6$, $F(B)$ is dense by Corollary~\ref{x:prop:density}, and hence every vertex lies in the component of $A$. In type $X_7$, the proof of Theorem~\ref{thm:jacobian-classification} shows that $F(B)\cup\bigl(-F(-B)\bigr)$ is dense. Thus every vertex lies in the component of $A$ or of $A[1]$. If these components coincided, then $F(B)$ would be dense, contradicting Theorem~\ref{thm:cluster-classification}.
		\end{proof}
		
		The additive reachability conjecture \cite[Conjecture~2.9]{BFL26} (see also \cite[Remark~5.9]{Q20}) predicts that the exchange graph of a cluster category is connected whenever some cluster-tilting object is connected to its suspension.
		
		We verify this conjecture under the hypotheses of Corollary~\ref{cor:gfan-silting-components}. Let $\mathcal{C}$ be the cluster category associated with $(Q,W)$ in the sense of Amiot \cite{A09}, using left dg modules. By \cite[Corollary~4.8]{AIR14}, the exchange graph of $\mathcal{C}$ is isomorphic to $\mathcal{G}(A)$, with $A$ and $A[1]$ corresponding to the canonical cluster-tilting object and its suspension, respectively. If the exchange graph is disconnected, then by Corollary~\ref{cor:gfan-silting-components} it has exactly two connected components, which are interchanged by the suspension. Thus no cluster-tilting object is connected to its suspension, as required.

\appendix
\section{Finite checks}\label{app:verification}
	In this appendix, we prove Lemmas~\ref{gp:lem:cover}, \ref{f:lem:cover}, \ref{gs:lem:cover} and \ref{x7:lem:cover}. While Lemma~\ref{gs:lem:cover} is proved by direct calculation, the other three proofs involve computer-assisted checks of systems of linear inequalities.
	
	\subsection{Method of verification}\label{app:method}
		For each finite check, we write down inequalities that any counterexample would have to satisfy. We then split into cases so that these inequalities are linear in the input coordinates or parameters and show that each resulting system has no solution.
		
		For example, the input used for Lemma~\ref{gp:lem:cover} satisfies
		\[
		x_1<0,\qquad x_2>0,\qquad x_3\le0,\qquad x_4\le0,
		\qquad x_3+x_4<0.
		\]
		The first mutation in $w_1$ gives
		\[
		\eta_1^B(\mathbf{x})=(-x_1,x_1+x_2,x_3,x_4).
		\]
		Since the next mutation is at vertex $2$, we split according to the sign of $x_1+x_2$ into the two cases
		\[
		x_1+x_2\ge0
		\qquad\text{and}\qquad
		-(x_1+x_2)>0.
		\]
		
		More generally, at each stage the current coordinates are linear forms in the input variables. If the coordinate to be mutated is $f$, then we split into the cases $f\ge0$ and $-f>0$ and, in each case, add the corresponding inequality to the conditions already imposed. Since the mutation formula is linear on each of these cases, the new coordinates are again linear forms in the same input variables. When the sign already follows from the conditions, no split is needed.
		
		Each finite check in Subsection~\ref{app:proofs} consists of a sequence of tests specified in the corresponding proof. For each test, we start from the original seed and input vector, retaining the inequalities imposed by the preceding tests. After applying the corresponding word and any prescribed relabeling, we express the conditions on the output by linear inequalities, splitting into further cases when necessary. We use the following three types of tests, sometimes in combination.
		
		\begin{enumerate}
			\item
			To require that a specified coordinate be negative, we impose
			\[
			(\eta_w^B(\mathbf{x}))_k<0,
			\]
			which is equivalent to $\mathbf{x}\notin E(w,k)$. If the output is relabeled by $P_\pi$, then the condition $(P_\pi\eta_w^B(\mathbf{x}))_k<0$ is equivalent to $\mathbf{x}\notin E(w,\pi(k))$.
			
			\item
			To require that the output lie outside the nonnegative orthant, we split according to its first negative coordinate:
			\[
			(\eta_w^B(\mathbf{x}))_1,\ldots, (\eta_w^B(\mathbf{x}))_{j-1}\ge0,
			\qquad (\eta_w^B(\mathbf{x}))_j<0
			\qquad (1\le j\le n).
			\]
			
			\item
			To require that the height not decrease, we split according to which linear form gives the maximum in the definition of $\mathfrak{m}$. For three linear forms $f_1,f_2,f_3$, we use the following disjoint cases:
			\[
			\begin{array}{c|c}
				\text{conditions}&\max\{f_1,f_2,f_3\}\\ \hline
				f_1\ge f_2,\ f_1\ge f_3&f_1\\
				f_2>f_1,\ f_2\ge f_3&f_2\\
				f_3>f_1,\ f_3>f_2&f_3.
			\end{array}
			\]
			When the height involves several arms, we apply this split to each arm to make the height conditions linear in every resulting case.
		\end{enumerate}
		
		At any stage of this procedure, we can discard a case if the following lemma shows that the inequalities imposed so far have no common solution.
		
		\begin{lemma}\label{app:lem:certificate}
			Let $f_1,\ldots,f_p,g_1,\ldots,g_q$ be linear forms with rational coefficients in real variables. The system
			\begin{equation}\label{app:eq:region}
				f_i\ge0\quad(1\le i\le p),\qquad
				g_j>0\quad(1\le j\le q)
			\end{equation}
			has no solution if there are nonnegative rational numbers $\alpha_i,\beta_j$ such that
			\[
			\sum_{i=1}^p\alpha_i f_i+\sum_{j=1}^q\beta_j g_j=0,\qquad
			\sum_{j=1}^q\beta_j>0.
			\]
		\end{lemma}
		
		\begin{proof}
			At any solution of \eqref{app:eq:region}, all terms in the sum are nonnegative and at least one term $\beta_jg_j$ is positive. Thus the sum cannot be zero.
		\end{proof}
		
		We call such a choice of coefficients $\alpha_i,\beta_j$ a \emph{certificate} for the system~\eqref{app:eq:region}. By clearing denominators, we may assume that all these coefficients are integers.
	
	\subsection{Proofs for the exceptional types}\label{app:proofs}
		The program \texttt{verify.py} performs the case splits described in Subsection~\ref{app:method} and checks the certificates using Lemma~\ref{app:lem:certificate}. The program and its data are provided in the supplement described in Subsection~\ref{app:files}.
		
		\subsubsection*{Type $G_2^{(\ast,+)}$}
		\begin{proof}[Proof of Lemma~\ref{gp:lem:cover}]
			Let $\mathbf{x}\in N\setminus T$ and set $H=h(\mathbf{x})$. The definitions of $N$ and $T$ give
			\[
			x_1<0,\qquad x_2>0,\qquad x_3\le0,\qquad x_4\le0,
			\qquad H=-x_3-x_4>0.
			\]
			
			Since $\{\mathbf{y}\in\mathbb{R}^4\mid y_1\ge0\}\subseteq T$, it suffices to show that
			\[
			(\delta_j(\mathbf{x}))_1\ge0
			\quad\text{or}\quad
			h(\delta_j(\mathbf{x}))<H
			\]
			for some $j\in\{1,2\}$. To rule out a counterexample, we first impose
			\[
			(\eta_{w_i}^B(\mathbf{x}))_{k_i}<0
			\qquad(i=1,\ldots,4)
			\]
			and then
			\[
			(\delta_j(\mathbf{x}))_1<0,\qquad
			h(\delta_j(\mathbf{x}))\ge H
			\qquad(j=1,2)
			\]
			in the indicated order. The program verifies a certificate for each case and hence proves that the resulting systems have no solution. Since $\mathbf{x}\notin E_i$ for all $i$, this proves the claim.
		\end{proof}
		
		\subsubsection*{Types $F_4^{(\ast,+)}$ and $F_4^{(\ast,\ast)}$}
		\begin{proof}[Proof of Lemma~\ref{f:lem:cover}]
			Let $\mathbf{x}\in N\setminus T$ and set $H=h(\mathbf{x})$. By the definitions of $N$ and $T$, we can write
			\[
			\begin{array}{c|c}
				B&\mathbf{x}\\ \hline
				B_+&(-c,\varepsilon_1u_1,\varepsilon_2u_2,\varepsilon_3u_3,-a,-b)\\
				B_\ast&(\varepsilon_3u_3,\varepsilon_2u_2,\varepsilon_1u_1,-c,-a,-b),
			\end{array}
			\]
			where
			\[
			a,b,u_1,u_2,u_3\ge0,\qquad c>0,\qquad H=a+b>0,
			\qquad \varepsilon_1,\varepsilon_2,\varepsilon_3\in\{1,-1\}.
			\]
			
			Using the pairs $(w_i,k_i)$ in Tables~\ref{f:tab:+E} and~\ref{f:tab:*E}, we first impose
			\[
			(\eta_{w_i}^B(\mathbf{x}))_{k_i}<0
			\qquad(i=1,\ldots,\ell)
			\]
			in this order for each choice of signs, with $\ell=10$ for $B=B_+$ and $\ell=14$ for $B=B_\ast$. Then we impose
			\[
			h(\delta_j(\mathbf{x}))\ge H\qquad(j=1,\ldots,m)
			\]
			in this order, with $m=2$ for $B=B_+$ and $m=4$ for $B=B_\ast$. The program verifies a certificate for each case and hence proves that the resulting systems have no solution. Since $\mathbf{x}\notin E_i$ for all $i$, there is some $j\in\{1,\ldots,m\}$ such that $h(\delta_j(\mathbf{x}))<H$.
		\end{proof}
		
		\subsubsection*{Type $G_2^{(\ast,\ast)}$}
		\begin{proof}[Proof of Lemma~\ref{gs:lem:cover}]
			Let $\mathbf{x}\in N\setminus T$ and set $H=h(\mathbf{x})$. By the definitions of $N$ and $T$, we can write
			\[
			\mathbf{x}=(x_1,x_2,-a,-b),\qquad H=a+b,\qquad s=x_1+x_2,
			\]
			where
			\[
			a,b\ge0,\quad H>0,\quad
			\frac H2\le x_2<H,\quad
			\frac{3H}{2}\le x_1<3H,\quad s<3H+b.
			\]
			We set $\delta_3=\delta_2\circ\tau_1\in\Gamma$ and compute the three output heights.
			
			For $\delta_1$, set $u=x_2-b$ and $v=x_1+3[u]_-$, where $v\ge0$ since $v\ge3H/2+3(H/2-b)=3a$ when $u<0$. A direct calculation gives
			\[
			\delta_1(\mathbf{x})=
			(-v,-a+[u]_+,-x_2+[u]_++v,-u).
			\]
			If $u\ge0$, then the sum of the third and fourth coordinates is $x_1-x_2\ge0$, and their difference is $s-2b\ge x_1-x_2$. If $u\le0$, then their sum is $s-2b\ge2a\ge0$, and their difference is no larger than this sum. In either case, we obtain
			\begin{equation}\label{app:gs:height1}
				h(\delta_1(\mathbf{x}))=s-2b.
			\end{equation}
			
			For $\delta_2$, a direct calculation gives
			\begin{equation}\label{app:gs:delta2}
				\begin{split}
					\delta_2(\mathbf{x})=
					\bigl(&3b-x_1,\ b-x_2,\ -a+[x_2-b]_++[x_1-3b]_+,\\ &b+[x_2-b]_-+[x_1-3b]_-\bigr)
				\end{split}
			\end{equation}
			for all $a,b\ge0$ and $x_1,x_2\in\mathbb{R}$. Taking the sum and difference of the third and fourth coordinates gives
			\begin{equation}\label{app:gs:height2}
				h(\delta_2(\mathbf{x}))=
				\max\bigl\{|s-H-2b|,\ -H+|x_2-b|+|x_1-3b|\bigr\}.
			\end{equation}
			
			For $\delta_3$, we claim that
			\begin{equation}\label{app:gs:height3}
				h(\delta_3(\mathbf{x}))=s-2H-2\min\{x_2,b\}
			\end{equation}
			whenever $s\ge2H+2b$. If $x_2\ge b$, then a direct calculation gives
			\[
			\tau_1(\mathbf{x})=(x_1,H-x_2,-u,-(H-u)).
			\]
			Since $\delta_3=\delta_2\circ\tau_1$, \eqref{app:gs:delta2} gives the third and fourth coordinates
			\[
			-u+[d]_+,\qquad a-u+[d]_-,
			\]
			where $d=x_1-3H+3u$. Their sum is $s-2H-2b\ge0$, and the fourth coordinate is nonnegative because it equals $H-x_2$ if $d\ge0$ and $s-2H-2b+u$ if $d\le0$. Thus their sum gives the height. If $x_2\le b$, then a direct calculation gives
			\[
			\begin{aligned}
				\tau_1(\mathbf{x})&=(x_1-3(b-x_2),a,b-x_2,-a-x_2),\\
				\delta_3(\mathbf{x})&=(3H-x_1,x_2,b-x_2,a+x_1-3H).
			\end{aligned}
			\]
			Since $s\ge2H+2b$, we have $a+x_1-3H\ge b-x_2\ge0$, which gives the height $s-2H-2x_2$ and proves~\eqref{app:gs:height3}.
			
			We now use these formulas to prove that the height decreases. If $s<H+2b$, then \eqref{app:gs:height1} gives $h(\delta_1(\mathbf{x}))<H$.
			
			Next, if $H+2b\le s<2H+2b$, then $0\le s-H-2b<H$ and
			\[
			\begin{aligned}
				s-4b&<2H-2b\le2H,\\
				4b-s&\le2b-H\le H,\\
				x_2-x_1+2b&\le2b-H/2\le3H/2,\\
				x_1-x_2-2b&=s-2x_2-2b<2H-2x_2\le H.
			\end{aligned}
			\]
			Since $|x_2-b|+|x_1-3b|$ is the maximum of these four expressions, it is less than $2H$, and hence \eqref{app:gs:height2} gives $h(\delta_2(\mathbf{x}))<H$.
			
			Finally, suppose that $2H+2b\le s<3H+b$. By \eqref{app:gs:height3}, we have
			\[
			h(\delta_3(\mathbf{x}))=\max\{s-2H-2b,x_1-x_2-2H\}<H,
			\]
			since $s<3H+b$, $x_1<3H$ and $x_2>0$.
		\end{proof}
		
		\subsubsection*{Type $X_7$}
		\begin{proof}[Proof of Lemma~\ref{x7:lem:cover}]
			Let $\mathbf{x}\in N\setminus T$ and set $H=h(\mathbf{x})$. Since the arms are normal, we have
			\[
			H=\sum_{i=2}^7x_i,\qquad \lambda(\mathbf{x})=2x_1+H.
			\]
			By the definitions of $N$ and $T$, we can write $x_1=-c$, where
			\[
			c>0,\qquad H>2c.
			\]
			Thus, by~\eqref{x7:eq:arm-order}, the arms with positive coordinate sum are precisely the first $r$ arms for some $r\in\{1,2,3\}$.
			
			First, suppose that $r=1$. Then
			\[
			\mathbf{x}=(-c,x_2,x_3,-a,a,-b,b),\qquad
			a,b,x_2,x_3\ge0,\qquad H=x_2+x_3>2c.
			\]
			Since $\mathbf{x}\notin T$, we have $x_2\ne2c$. If $x_2>2c$, then a direct calculation gives
			\[
			\delta_{14}(\mathbf{x})=(c,x_3,x_2-4c,-b,b,-a,a),
			\]
			whose height is
			\[
			\max\{H-4c,\ 4c-H,\ x_3-x_2+4c\}<H,
			\]
			by $c>0$, $H>2c$ and $x_2>2c$, respectively. If $x_2<2c$, then a direct calculation gives
			\[
			\delta_{15}(\mathbf{x})=
			\bigl(c-x_2,\ -x_2+4[x_2-c]_+,\ x_3+4[x_2-c]_-,\ -b,b,-a,a\bigr),
			\]
			whose first arm coordinates have sum and difference
			\[
			H+2x_2-4c,\qquad 4|x_2-c|-H.
			\]
			Since $0\le x_2<2c$ and $H>2c$, we have
			\[
			-H<H+2x_2-4c<H,\qquad 4|x_2-c|-H\le4c-H<H,
			\]
			which gives $h(\delta_{15}(\mathbf{x}))<H$.
			
			Next, suppose that $r=2$. Then
			\[
			\mathbf{x}=(-c,x_2,x_3,x_4,x_5,-a,a),\qquad
			H=x_2+x_3+x_4+x_5,
			\]
			where
			\[
			a,x_2,x_3,x_4,x_5\ge0,\qquad c>0,\qquad H>2c,
			\]
			\[
			x_2+x_3>0,\qquad x_4+x_5>0.
			\]
			For an input satisfying these conditions, we impose
			\[
			h(\delta_j(\mathbf{x}))\ge H\qquad(j=3,5,7,10)
			\]
			in the indicated order. The program verifies a certificate for each case and hence proves that the resulting systems have no solution. Thus there is some $j\in\{3,5,7,10\}$ such that $h(\delta_j(\mathbf{x}))<H$.
			
			Finally, suppose that $r=3$. Then
			\[
			\mathbf{x}=(-c,x_2,x_3,x_4,x_5,x_6,x_7),\qquad
			H=\sum_{i=2}^7x_i,
			\]
			where
			\[
			x_2,\ldots,x_7\ge0,\qquad c>0,\qquad H>2c,
			\]
			\[
			x_2+x_3>0,\qquad x_4+x_5>0,\qquad x_6+x_7>0.
			\]
			For an input satisfying these conditions, we first impose
			\[
			\eta_{w_i}^B(\mathbf{x})\notin\mathbb{R}_{\ge0}^7
			\qquad(i=1,\ldots,11)
			\]
			and then
			\[
			h(\delta_j(\mathbf{x}))\ge H\qquad(j=1,\ldots,13)
			\]
			in the indicated order. The program verifies a certificate for each case and hence proves that the resulting systems have no solution. Since $\mathbf{x}\notin E_i$ for all $i$, there is some $j\in\{1,\ldots,13\}$ such that $h(\delta_j(\mathbf{x}))<H$.
		\end{proof}
	
	\subsection{Verification files}\label{app:files}
		The following verification files are included in the ancillary material accompanying this paper:
		\begin{itemize}
			\item \texttt{verify.py}: the verification program;
			\item \texttt{data.json}: the exchange matrices, words, permutations, input conditions and tests;
			\item \texttt{certificates.json.gz}: the certificates with nonnegative integer coefficients.
		\end{itemize}
		The author used ChatGPT (OpenAI) to assist in writing and testing \texttt{verify.py}. The verification itself requires Python 3.9 or later and uses only the standard library. To perform all the checks, run \texttt{python3 verify.py} in the directory containing the three files. The program checks that each mutation word listed as a loop in \texttt{data.json} returns to the initial matrix after the specified relabeling. Then it performs the case splits of Subsection~\ref{app:method} and verifies each certificate by exact integer arithmetic. For a strict inequality with zero left-hand side, or a pair of opposite inequalities of which at least one is strict, it constructs the certificate directly. It reads the remaining certificates from \texttt{certificates.json.gz}.
		
		The table lists the task names printed by \texttt{verify.py}, where $\sigma$ ranges over the eight strings of three signs, from \texttt{+++} to \texttt{---}.
		\begin{center}
		  \begin{tabular}{@{}llr@{}}
		    Task name & Statement & Checks \\
		    \hline
		    \texttt{Gplus-descent}
		      & Lemma~\ref{gp:lem:cover} & 1 \\
		    \texttt{Fplus-descent-}$\sigma$
		      & Lemma~\ref{f:lem:cover} & 8 \\
		    \texttt{Fstar-descent-}$\sigma$
		      & Lemma~\ref{f:lem:cover} & 8 \\
		    \texttt{X7-two-arms}, \texttt{X7-three-arms}
		      & Lemma~\ref{x7:lem:cover} & 2 \\
		    \hline
		    \texttt{Fplus-zero-}$\sigma$
		      & Proposition~\ref{f:prop:terminal}, $h=0$ & 8 \\
		    \texttt{Fstar-zero-}$\sigma$
		      & Proposition~\ref{f:prop:terminal}, $h=0$ & 8
		  \end{tabular}
		\end{center}
		The first four rows give the 19 checks used in Subsection~\ref{app:proofs}. The last two rows give 16 additional checks of the height-zero case proved directly in Proposition~\ref{f:prop:terminal}. In all 35 checks, the program rules out every case.
		
		The stored certificates were obtained by using numerical linear programming to find candidate coefficients and then checking them exactly using Lemma~\ref{app:lem:certificate}.

\section*{Acknowledgements}
	This work was supported by JSPS KAKENHI Grant Number JP21K13761.

\section*{Declaration of generative AI and AI-assisted technologies}
	During the preparation of this work, ChatGPT (OpenAI) was used to assist with developing and reviewing mathematical arguments, writing and testing the verification program described in Appendix~\ref{app:verification}, and improving the exposition. The author reviewed and revised the content as appropriate and takes full responsibility for the mathematical correctness of the results and the final content of the manuscript and the accompanying verification files.

\bibliographystyle{alpha}
\bibliography{bib}

\end{document}